\documentclass[11pt,a4paper]{article}
\usepackage[a4paper,left=28mm,right=28mm,top=26mm,bottom=27mm,headheight=15pt]{geometry}
\usepackage{amsmath,amssymb,amsthm,mathrsfs,mathtools}
\usepackage{booktabs,tabularx,array,enumitem,fancyhdr,xcolor}
\usepackage{tikz}
\usepackage[unicode,colorlinks=true,linkcolor=blue!40!black,citecolor=blue!40!black,urlcolor=blue!40!black]{hyperref}
\hypersetup{pdftitle={Endpoint Estimates for Planar Homogeneous Singular Integrals},pdfsubject={Rough singular integrals and endpoint estimates},pdfauthor={Jiecheng Chen, Dashan Fan, Meng Wang}}
\allowdisplaybreaks[2]
\numberwithin{equation}{section}
\newtheorem{theorem}{Theorem}[section]

\newtheorem{lemma}[theorem]{Lemma}
\newtheorem{proposition}[theorem]{Proposition}

\newtheorem{introcorollary}{Corollary}

\theoremstyle{definition}

\theoremstyle{remark}
\newtheorem{remark}[theorem]{Remark}
\newtheorem*{unnumberedremark}{Remark}
\newcommand{\R}{\mathbb R}

\newcommand{\supp}{\operatorname{supp}}
\newcommand{\Av}{\operatorname{Av}}

\newcommand{\dd}{\,\mathrm d}

\newcommand{\WL}{L^{1,\infty}}
\newcommand{\norm}[1]{\lVert#1\rVert}

\newcommand{\one}{\mathbf 1}
\newcommand{\dist}{\operatorname{dist}}

\newcommand{\logsum}{\mathcal L}

\DeclareTextSymbolDefault{\textasteriskcentered}{OMS}
\DeclareTextSymbolDefault{\textdagger}{OMS}
\DeclareTextSymbolDefault{\textdaggerdbl}{OMS}
\title{\textbf{Endpoint Estimates for Planar Homogeneous Singular Integrals}}
\author{%
  Jiecheng Chen\thanks{\raggedright School of Mathematical Sciences,
    Zhejiang Normal University, Jinhua 321004, China.
    \mbox{Email: \texttt{jcchen@zjnu.edu.cn}.}}
  \and
  Dashan Fan\thanks{\raggedright School of Mathematical Sciences,
    Zhejiang Normal University, Jinhua 321004, China;
    Department of Mathematical Sciences, University of Wisconsin--Milwaukee,
    Milwaukee, WI 53211, USA.
    \mbox{Email: \texttt{fan@uwm.edu}.}}
  \and
  Meng Wang\thanks{\raggedright School of Mathematical Sciences, Zhejiang University,
    Hangzhou 310058, China.
    \mbox{Email: \texttt{mathdreamcn@zju.edu.cn}}}
\and  Dang Zheng\thanks{\raggedright School of Mathematical Sciences,
	Zhejiang Normal University, Jinhua 321004, China.
	\mbox{Email: \texttt{202520500542@zjnu.edu.cn}.}}}
\date{}
\begin{document}
\maketitle
\vspace{-1.3em}

\begin{abstract}
	
	Let $T_\Omega$ be the homogeneous singular integral on
	$\mathbb R^2$ and $T_\Omega^*$ its maximal truncation.
	For $\Omega\in H^1(S^1)$ of mean zero, we establish an
	$L\log L$ distribution estimate and a local integral estimate
	for $T_\Omega^*$. The logarithmic exponent in the latter
	estimate is sharp.
	
The weak $(1,1)$ estimate for $T_\Omega$ fails in general
for mean-zero $H^1(S^1)$ kernels. In fact, we construct
a real even counterexample satisfying
$\widehat\Omega(2m)>0$ for every nonzero integer $m$.

	We prove that $T_\Omega^*$ is of weak type $(1,1)$ if
	$\Omega$ admits a decomposition into mean-zero functions
	supported on pairs of antipodal arcs, with a uniform local
	$L\log L$ bound and a logarithmic summability condition
	on the coefficients. In particular, this holds for odd
	kernels in the Taibleson--Weiss block space.
	
	If each function is supported on a single arc and satisfies
	the same size and cancellation conditions, we obtain a weak
	$(1,1)$ estimate for $T_\Omega$ under a weaker summability
	condition. We group the arcs according to their lengths and
	impose the logarithmic summability condition only on the sums
	of the absolute values of the coefficients in each group.
	Arbitrary overlap is allowed. The two resulting classes of
	kernels are incomparable and both strictly contain the
	mean-zero subspace of $L\log L(S^1)$.

\end{abstract}

\newpage
\begingroup\small\setcounter{tocdepth}{2}\tableofcontents\endgroup
\newpage

\section{Introduction and main results}
\label{sec:intro}

\subsection{Background and motivation}\label{sec:intro-background}

Let \(\sigma\) denote arc-length measure on \(S^1\), with
\(\sigma(S^1)=2\pi\), and \(\dist\) the corresponding geodesic
distance. For each arc \(I\subset S^1\), write \(|I|=\sigma(I)\). For a function space \(X\) on \(S^1\), we write
\[
X_0=\left\{h\in X:\int_{S^1}h\,\dd\sigma=0\right\}.
\]
For distributions, \(\int_{S^1}h\,\dd\sigma\) denotes
\(\langle h,1\rangle\). We use the same notation on \(S^{n-1}\).

Let \(\Omega\in L^1_0(S^1)\). For \(r>0\), define
\[
T_{\Omega,r}f(x)=\int_{|x-y|>r}
\frac{\Omega\big((x-y)/|x-y|\big)}{|x-y|^2}f(y)\,\dd y.
\]
The maximal truncation is \(T_\Omega^*f(x)=\sup_{r>0}|T_{\Omega,r}f(x)|\).
For \(f\in C_c^\infty(\R^2)\), set
\(T_\Omega f(x)=\lim_{r\to0+}T_{\Omega,r}f(x)\). The limit exists by cancellation.

Calder\'on and Zygmund \cite{CZ} proved that \(T_\Omega\) and
\(T_\Omega^*\) are bounded on \(L^p(\R^n)\), \(1<p<\infty\), for
kernels \(\Omega\in (L\log L)_0(S^{n-1})\), \(n\ge2\).
The endpoint question is whether these operators are of weak type
\((1,1)\) under the same condition on \(\Omega\).

Christ and Rubio de Francia
\cite{ChristRubio} proved that \(T_\Omega\) is of weak type \((1,1)\)
in the plane. As Seeger \cite[Section~1]{Seeger} noted, they also
obtained this estimate for \(3\le n\le7\) in unpublished work.
Seeger proved the estimate for all \(n\ge2\).
Lai \cite{Lai} proved the weak \((1,1)\)
estimate for \(T_\Omega^*\). Under the same assumption, Bhojak and
Shrivastava \cite[Theorem~3.1]{BhojakShrivastava} proved weak \((1,1)\)
estimates for the \(q\)-variation, \(q>2\), and the jump operators
associated with \(\{T_{\Omega,r}\}_{r>0}\). Chen and Ji
\cite[Theorem~1.2]{ChenJiOsc} obtained the weak \((1,1)\) estimate
for maximal truncations of singular integrals with real polynomial
phases \(P(x,y)\).

Chen, Wang, and Wu \cite{ChenWangWu} proved that \(T_\Omega\) is
of weak type \((1,1)\) on \(\R^n\), \(n\ge2\), for kernels
in \((B_q^{0,0})_0(S^{n-1})\), \(q>1\).
For the relation between block spaces defined using spherical caps
and \(L\log L(S^{n-1})\), see \cite[Remark~1.7]{ChenJiWangWu}.

Here \(H^1(S^1)\) denotes the real-variable Hardy space on the circle.
We have \(L\log L(S^1)\subset H^1(S^1)\). Coifman and Weiss
\cite{CoifmanWeiss} proved that \(T_\Omega\) is bounded on
\(L^p(\R^2)\) for \(1<p<\infty\) when \(\Omega\in H^1_0(S^1)\).
Connett \cite{Connett} and Ricci and Weiss
\cite{RicciWeiss} proved the corresponding result in higher
dimensions. For \(\Omega\in H^1_0(S^{n-1})\), \(n\ge2\),
Fan and Pan \cite[Theorem~1.2]{FanPan} and, independently,
Grafakos and Stefanov \cite[Theorem~12]{GrafakosStefanovSurvey}
proved that \(T_\Omega^*\) is bounded on \(L^p(\R^n)\)
for \(1<p<\infty\).

Stefanov \cite[Theorem~1]{Stefanov} considered kernels
\(\Omega=\sum_{\nu=1}^N c_\nu a_\nu\), where the \(a_\nu\) are
\(H^1(S^1)\) atoms supported on arcs of comparable lengths with
suitably separated centers. He proved that the weak \((1,1)\)
norm of \(T_\Omega\) is at most \(C\sum_{\nu=1}^N|c_\nu|\),
where \(C\) is independent of \(N\) and the lengths of the arcs.
Chen and Zhu \cite{ChenZhu} proved that \(T_\Omega\) is of weak type
\((1,1)\) for a class of kernels in
\(H^1_0(S^1)\setminus L\log L(S^1)\).

A natural question is whether \(T_\Omega\) is of weak type
\((1,1)\) for every \(\Omega\in H^1_0(S^1)\)
(see \cite[p.~1206]{Bhojak}).
In Theorem~\ref{thm:counterexample} we give a real even counterexample.

Grafakos and Stefanov \cite[Question~3]{GrafakosStefanovSurvey}
asked whether \(T_\Omega\) is of weak type \((1,1)\) for every odd
integrable kernel. Huang and Wang \cite{HuangWang} gave sufficient
conditions on odd kernels for \(T_\Omega\) to be of weak type \((1,1)\).

For \(\Omega\in H^1_0(S^1)\), we prove an \(L\log L\)
distribution estimate and a local integral estimate for \(T_\Omega^*\). Our first two results also hold in higher dimensions
(see the remark following Theorem~\ref{maxmain}).
The distribution estimate gives almost-everywhere existence of the
principal value for \(f\in L\log L(\R^2)\).
We use the notation
\[
\|g\|_{L^{1,\infty}}=\sup_{\lambda>0}\lambda|\{x:|g(x)|>\lambda\}|.
\]
For \(\alpha>0\), set
\(\Phi_\alpha(t)=t\log^\alpha(e+t)\) and
\[
\norm{h}_{L(\log L)^\alpha(S^1)}
=\inf\left\{\lambda>0:
\int_{S^1}\Phi_\alpha(|h|/\lambda)\,\dd\sigma\le1\right\}.
\]

\begin{theorem}\label{mainorlicz}
	Suppose \(\Omega\in H^1_0(S^1)\). Set \(A=\|\Omega\|_{H^1}\)
	and \(\Phi(t)=t\log(e+t)\). Then for each \(f\in L^1(\R^2)\)
	and \(\lambda>0\),
	\begin{equation}\label{eq:general-modular}
		|\{x:T_\Omega^*f(x)>\lambda\}|
		\le C\int_{\R^2}\Phi(A|f(x)|/\lambda)\,\dd x.
	\end{equation}
	If \(E\subset\R^2\) is measurable with \(0<|E|<\infty\) and \(\|f\|_1>0\), then
	\begin{equation}\label{eq:general-local}
		\int_E T_\Omega^*f(x)\,\dd x
		\le CA\int_{\R^2}|f(x)|
		\log\!\left(e+\frac{|E||f(x)|}{\|f\|_1}\right)\dd x.
	\end{equation}
	For every \(f\in L\log L(\R^2)\), the limit
	\(T_\Omega f=\lim_{r\to0+}T_{\Omega,r}f\) exists almost everywhere.
	For such \(f\), estimates \eqref{eq:general-modular} and
	\eqref{eq:general-local} hold with \(|T_\Omega f|\) in place of
	\(T_\Omega^*f\).
\end{theorem}

The exponent of the logarithm in \eqref{eq:general-local} is sharp
(see Remark~\ref{rem:local-sharp}).

\begin{unnumberedremark}
	If $\Omega$ admits an $H^1(S^1)$ atomic decomposition
	$\Omega=\sum_{\nu\ge1}c_\nu a_\nu$ with
	$|c_\nu|\lesssim 1/(\nu\log^2\nu)$ for $\nu\ge3$,
	then \eqref{eq:general-modular} holds with
	$\Phi(t)$ replaced by $t\log\log(e^e+t)$,
	with a constant depending on the decomposition.
\end{unnumberedremark}

\subsection{Atomic decompositions and maximal truncations}\label{sec:intro-atoms}

We next give a condition on the coefficients of an atomic decomposition
of \(\Omega\) under which \(T_\Omega^*\) is of weak type \((1,1)\).
An \(H^1(S^1)\) atom \(a\) is supported in an arc \(I\), possibly
\(S^1\), and satisfies \(\int_{S^1}a\,\dd\sigma=0\) and
\(\|a\|_\infty\le |I|^{-1}\).
For a nonnegative sequence \(d=(d_\nu)\) with
\(0<\sum_\nu d_\nu<\infty\), set
\begin{equation}\label{eq:log-sum-def}
	\logsum(d)=\sum_{d_\nu>0}d_\nu
	\log\!\left(\frac{e\sum_\mu d_\mu}{d_\nu}\right).
\end{equation}
Set \(\logsum(0)=0\) and \(\logsum(d)=\infty\) if
\(\sum_\nu d_\nu=\infty\). The Taibleson--Weiss block spaces use
the same coefficient sum \eqref{eq:log-sum-def}
\cite[Section~3.3.1]{CerdaCollMartin}.

\smallskip
\noindent\textbf{Definition.}
Let \(X\) be one of \(\mathcal A\), \(B_\infty^{\mathrm{TW}}(S^1)\)
and \(\mathcal C\). A function \(\Omega\) belongs to \(X\) if it admits
a decomposition \(\Omega=\sum_\nu c_\nu a_\nu\) with
\(\logsum((|c_\nu|)_\nu)<\infty\), where the \(a_\nu\) satisfy
the corresponding condition below.
\begin{enumerate}[label=(\roman*),itemsep=2pt]
	\item In \(\mathcal A\), the \(a_\nu\) are \(H^1(S^1)\) atoms.
	\item In \(B_\infty^{\mathrm{TW}}(S^1)\), the \(a_\nu\) are blocks.
	A block \(b\) is supported in an arc \(I\), possibly \(S^1\), and
	satisfies \(\|b\|_\infty\le |I|^{-1}\).
	We write \(B_{\rm odd}\) for the odd functions in this space.
	The odd part \(b_{\rm o}(\theta)=(b(\theta)-b(-\theta))/2\)
	of a block \(b\) satisfies \(\supp b_{\rm o}\subset I\cup(-I)\)
	and \(\int_{I\cup(-I)} b_{\rm o}\,\dd\sigma=0\).
	The integral over \(I\) alone need not vanish. This leads us to
	consider pairs of antipodal arcs.
	\item In \(\mathcal C\), the \(a_\nu\) are \(\mathcal C\) atoms.
	A \(\mathcal C\) atom \(a\) has mean zero, is supported in
	\(I\cup(-I)\) for some arc \(I\), possibly \(S^1\), and satisfies
	\begin{equation*}
		\int_{S^1}|a|\log(e+|I|\,|a|)\,\dd\sigma\le1.
		\tag{\ref*{eq:log-sum-def}a}\label{eq:paired-local}
	\end{equation*}
\end{enumerate}
We set \(\|\Omega\|_X=\inf\logsum((|c_\nu|)_\nu)\), where the infimum
is over all such decompositions. The series converges absolutely in
\(L^1(S^1)\) since \(\|a_\nu\|_1\le1\) and
\(\sum_\nu|c_\nu|\le\logsum((|c_\nu|)_\nu)\).

We obtain \(\mathcal A\) from the atomic definition of \(H^1_0(S^1)\)
by replacing \(\sum_\nu|c_\nu|<\infty\) with
\(\logsum((|c_\nu|)_\nu)<\infty\). Equivalently, we require each
block in a Taibleson--Weiss decomposition to have mean zero.

If \(a\) is an \(H^1(S^1)\) atom or the odd part of a
Taibleson--Weiss block, then \(a/2\) is a \(\mathcal C\) atom.
Taking odd parts in a block decomposition of an odd kernel leaves
the kernel unchanged. Hence \(\mathcal A\subset\mathcal C\) and
\(B_{\rm odd}\subset\mathcal C\).

\begin{theorem}\label{maxmain}
	Let \(f\in L^1(\R^2)\). If \(\Omega\in\mathcal C\), then the
	principal value \(T_\Omega f\) exists almost everywhere and
	\begin{equation*}
		\|T_\Omega^*f\|_{L^{1,\infty}}
		\le C\|\Omega\|_{\mathcal C}\|f\|_1.
		\tag{\ref*{eq:log-sum-def}b}\label{eq:paired-maximal}
	\end{equation*}
\end{theorem}

\begin{unnumberedremark}
Theorems~\ref{mainorlicz} and~\ref{maxmain}, together with
the remark following the former, hold on \(\R^n\), \(n\ge2\).
\end{unnumberedremark}

For \(f\in L^1(\R^2)\), Theorem~\ref{maxmain} gives the following estimates.
\begin{align}
	\|T_\Omega^*f\|_{L^{1,\infty}}
	&\le C\|\Omega\|_{\mathcal A}\|f\|_1,
	&&\Omega\in\mathcal A,
	\label{eq:atomic-maximal}\\
	\|T_\Omega^*f\|_{L^{1,\infty}}
	&\le C\|\Omega\|_{B_\infty^{\mathrm{TW}}}\|f\|_1,
	&&\Omega\in B_{\rm odd}.
	\label{eq:odd-maximal}
\end{align}
More generally, if \(\Omega=g+h+o\in(L\log L+\mathcal A+B_{\rm odd})_0\), with
\(g\in L\log L(S^1)\), \(h\in\mathcal A\), and \(o\in B_{\rm odd}\),
then
\begin{equation}\label{eq:maximal-sum-space}
	\|T_\Omega^*f\|_{L^{1,\infty}}
	\le C\bigl(\|g\|_{L\log L(S^1)}+\|h\|_{\mathcal A}
	+\|o\|_{B_\infty^{\mathrm{TW}}}\bigr)\|f\|_1.
\end{equation}

The case \(h=o=0\) in \eqref{eq:maximal-sum-space} is Lai's estimate
\cite{Lai}.  Estimate~\eqref{eq:odd-maximal} gives a partial affirmative
answer to Question~3 of Grafakos and Stefanov
\cite{GrafakosStefanovSurvey} in the plane, even for maximal truncations.

We have
\[
(L\log L)_0\subsetneq (L\log L+\mathcal A)_0
\subsetneq (L\log L+\mathcal A+B_{\rm odd})_0\subsetneq\mathcal C.
\]
The kernel \(\Omega_2\) in \eqref{explicit} belongs to \(\mathcal A\)
and lies outside \(L(\log L)^\alpha\) for every \(\alpha>0\).
Proposition~\ref{prop:tw-kernels} gives an odd kernel in
\(B_{\rm odd}\setminus H^1(S^1)\), whereas
\(L\log L+\mathcal A\subset H^1(S^1)\).
For the last inclusion, Proposition~\ref{prop:tw-atomic-comparison}
gives a real even kernel in \(H^1_0(S^1)\cap B_\infty^{\rm TW}\cap\mathcal C\)
outside \(L\log L+\mathcal A+B_{\rm odd}\).
It fails the Grafakos--Stefanov condition
\cite[(17)]{GrafakosStefanovSurvey} for every \(\alpha>0\).

Replacing \eqref{eq:paired-local} by \(\|a\|_\infty\le |I|^{-1}\)
gives exactly \(\mathcal A+B_{\rm odd}\).
Indeed, we may take \(|I|\le\pi\). The even part of \(a\) has integral
zero on each of \(I\) and \(-I\). Its restrictions are \(H^1(S^1)\)
atoms, and those of the odd part are Taibleson--Weiss blocks.
Repeating the coefficients preserves logarithmic summability by
\eqref{eq:log-join}. Conversely, every \(H^1(S^1)\) atom and the odd
part of every Taibleson--Weiss block satisfy the new bound.

Chen and Ji \cite[(1.1) and Theorem~1.5]{ChenJiHC} proved that the rough maximal operator
\[
\mathcal M_\Omega f(x)=\sup_{r>0}\frac{1}{r^2}
\int_{|y|<r}|\Omega(y/|y|)|\,|f(x-y)|\,\dd y
\]
is of weak type \((1,1)\) for \(\Omega\in L\log L+\mathcal{HC}\),
where \(\mathcal{HC}\) is their Hausdorff--Choquet space on \(S^1\).
By Remark~\ref{prop:hccomparison},
\(\mathcal C\) and \((L\log L+\mathcal{HC})_0\) are incomparable.

\subsection{Summation according to arc length}\label{sec:intro-scales}

Proposition~\ref{equal} extends Stefanov's estimate \cite[Theorem~1]{Stefanov}
for \(T_\Omega\) to atoms on arcs of comparable lengths with arbitrary
overlap. We first sum the absolute values of their coefficients and
then apply Lemma~\ref{sumlemma} to the operators at different scales.

Let \(\Omega=\sum_\nu c_\nu a_\nu\), where \(a_\nu\) is supported
in an arc \(I_\nu\). Set \(k_\nu=0\) if \(|I_\nu|>1/2\).
Otherwise, choose \(k_\nu\ge1\) so that
\(2^{-k_\nu-1}<|I_\nu|\le 2^{-k_\nu}\).
For \(k\ge0\), set \(A_k=\sum_{\nu:k_\nu=k}|c_\nu|\).

\noindent\textbf{Definition.}
Let \(\Phi(t)=t\log(e+t)\). We write \(\mathcal A_{\rm sc}\) and
\(\mathcal A_{\rm sc}^{\Phi}\) for the spaces of sums as above with
\(\logsum((A_k)_k)<\infty\), subject to the following conditions.
\begin{enumerate}[label=(\roman*),itemsep=2pt]
\item In \(\mathcal A_{\rm sc}\), each \(a_\nu\) is an
\(H^1(S^1)\) atom on \(I_\nu\), with
\(\|a_\nu\|_\infty\le |I_\nu|^{-1}\).	\item In \(\mathcal A_{\rm sc}^{\Phi}\), each \(a_\nu\) satisfies
	\(\supp a_\nu\subset I_\nu\), \(\int_{I_\nu}a_\nu\,\dd\sigma=0\) and
	\[
	\int_{I_\nu}|a_\nu|\log(e+|I_\nu|\,|a_\nu|)\,\dd\sigma\le1.
	\]
\end{enumerate}
For either space \(X\), set \(\|\Omega\|_X=\inf\logsum((A_k)_k)\),
where the infimum is over all such decompositions and choices of
the arcs \(I_\nu\). Since \(\sum_\nu|c_\nu|=\sum_k A_k\le\logsum((A_k)_k)\),
the series converges absolutely in \(L^1(S^1)\).

The four spaces are related as follows.
\[
\begin{array}{c|cc}
	& |I|\|a\|_\infty\le1
	& \displaystyle\int_{S^1}\Phi(|I|\,|a|)\dd\sigma\le |I|\\[5pt]
	\hline
	\logsum((|c_\nu|)_\nu)<\infty
	& \mathcal A & \mathcal C\\[3pt]
	\logsum((A_k)_k)<\infty
	& \mathcal A_{\rm sc} & \mathcal A_{\rm sc}^{\Phi}
\end{array}
\]
The atoms are supported in \(I\cup(-I)\) and have mean zero
there in \(\mathcal C\), and in \(I\) in the other three spaces.

The size condition in \(\mathcal A_{\rm sc}^{\Phi}\) is the same as
in \eqref{eq:paired-local}. Here we use cancellation on each supporting
arc to estimate the sum of the terms with the same \(k_\nu\).

\begin{theorem}\label{thm:scale}
	If \(\Omega\in\mathcal A_{\rm sc}^{\Phi}\), then \(T_\Omega\),
	initially defined on \(C_c^\infty(\R^2)\), extends by density to a
	bounded operator from \(L^1(\R^2)\) to \(L^{1,\infty}(\R^2)\), with
	\[
	\|T_\Omega f\|_{L^{1,\infty}}
	\le C\|\Omega\|_{\mathcal A_{\rm sc}^{\Phi}}\|f\|_1.
	\]
\end{theorem}
For \(0\ne g\in(L\log L)_0\), the function
\(g/(2\pi\|g\|_{L\log L})\) is an atom for both
\(\mathcal C\) and \(\mathcal A_{\rm sc}^{\Phi}\)
with \(I=S^1\). Moreover, Proposition~\ref{prop:tw-atomic-comparison}
shows that
\[
(L\log L)_0\subsetneq
\mathcal C\cap\mathcal A_{\rm sc}^{\Phi}.
\]
The two spaces \(\mathcal C\) and \(\mathcal A_{\rm sc}^{\Phi}\)
are incomparable by Proposition~\ref{prop:scale-example}.
\begin{introcorollary}\label{cor:scale-sum}
	We have
	\begin{equation*}
		\mathcal C+\mathcal A_{\rm sc}^{\Phi}
		=\mathcal A_{\rm sc}^{\Phi}+B_{\rm odd}
		\tag{\ref*{eq:maximal-sum-space}a}\label{eq:sum-spaces}
	\end{equation*}
	with equivalent quasi-norms.
	For \(\Omega\) in this sum space, \(T_\Omega\) extends by density to
	\(L^1(\R^2)\), with
	\begin{equation*}
		\|T_\Omega f\|_{L^{1,\infty}}
		\le C\|\Omega\|_{\mathcal C+\mathcal A_{\rm sc}^{\Phi}}\|f\|_1.
		\tag{\ref*{eq:maximal-sum-space}b}\label{eq:sum-bound}
	\end{equation*}
\end{introcorollary}
Here \(\|\Omega\|_{X+Y}=\inf_{\Omega=g+h}(\|g\|_X+\|h\|_Y)\).

To prove \eqref{eq:sum-spaces}, let \(a\) be a \(\mathcal C\) atom.
Taking a semicircle if necessary, we may assume \(|I|\le\pi\).
Since \(a\) has mean zero,
\[
a=\sum_{\pm}\left(a-\frac1{|I|}\int_{\pm I}a\,\dd\sigma\right)
\one_{\pm I}
+\left(\int_I a\,\dd\sigma\right)
\frac{\one_I-\one_{-I}}{|I|}.
\]
By Jensen's inequality, half of each summand in the sum is an
\(\mathcal A_{\rm sc}^{\Phi}\) atom. The last term is an odd
difference of two Taibleson--Weiss blocks since \(\|a\|_1\le1\).
Thus \eqref{eq:log-group}, \eqref{eq:log-join} and
\(B_{\rm odd}\subset\mathcal C\) give \eqref{eq:sum-spaces}.
Estimate~\eqref{eq:sum-bound} follows from
Theorems~\ref{maxmain} and~\ref{thm:scale}.

\subsection{Fourier conditions}\label{sec:intro-fourier}

The definition of \(\mathcal A_{\rm sc}\) requires an atomic
decomposition of \(\Omega\). We give two sufficient conditions in
terms of its Littlewood--Paley pieces.

Write \(\omega(t)=(\cos t,\sin t)\) and
\(\widehat h(m)=(2\pi)^{-1}\int_0^{2\pi}h(\omega(t))e^{-imt}\,\dd t\)
for \(h\in L^1(S^1)\). We use the same notation for distributions.
Fix a real even \(\chi\in C_c^\infty((-2,2))\) equal to one on
\([-1,1]\). Set \(\widehat{\Delta_0 h}(m)=\chi(m)\widehat h(m)\) and, for \(j\ge1\),
\[
\widehat{\Delta_j h}(m)
=[\chi(2^{-j}m)-\chi(2^{1-j}m)]\widehat h(m).
\]
For \(h\in\mathcal D'(S^1)\), set \(w_j=\log(e+j)\) and
\begin{equation}\label{eq:fourier-definitions}
	\|h\|_{\mathcal E}=\logsum((\|\Delta_j h\|_1)_j),\quad
	\|h\|_{F_{\log}}=
	\left\|\left(\sum_{j\ge0}w_j^2|\Delta_j h|^2\right)^{1/2}\right\|_1.
\end{equation}
We define \(\mathcal E\) and \(F_{\log}\) by finiteness of the respective
quantities in \eqref{eq:fourier-definitions}. In \(\mathcal E\) we apply
\eqref{eq:log-sum-def} to \(\|\Delta_j h\|_1\) in place of \(A_j\).

\begin{introcorollary}\label{mainweak}
	We have
	\begin{equation}\label{eq:fourier-inclusions}
		\mathcal E_0+(F_{\log})_0\hookrightarrow\mathcal A_{\rm sc}.
	\end{equation}
	Let \(Y=\mathcal E\) or \(F_{\log}\). If \(\Omega=g+h\) has mean zero,
	with \(g\in L\log L(S^1)\) and \(h\in Y\), then \(T_\Omega\) extends
	by density to \(L^1(\R^2)\), with
	\begin{equation}\label{eq:fourier-bound}
		\|T_\Omega f\|_{L^{1,\infty}}
		\le C\bigl(\|g\|_{L\log L}+\|h\|_Y\bigr)\|f\|_1.
	\end{equation}
\end{introcorollary}

By \eqref{eq:log-sum-weight} and the triangle inequality,
\begin{equation}\label{eq:frequency-weighted}
	\|h\|_{\mathcal E}+\|h\|_{F_{\log}}
	\lesssim\sum_{j\ge0}\log(e+j)\|\Delta_j h\|_1.
\end{equation}
The same sufficient conditions hold with \((1+j)^b\) in place of
\(\log(e+j)\) for any \(b>0\).

\subsection{A counterexample}\label{sec:intro-counterexample}

We now return to the question of weak type \((1,1)\)
for kernels in \(H^1_0(S^1)\).

\begin{theorem}\label{thm:counterexample}
	There exists a real even function \(\Omega\in H^1_0(S^1)\)
	such that \(\widehat\Omega(2m)>0\) for all \(m\in\mathbb Z\setminus\{0\}\)
	and \(T_\Omega\) is not of weak type \((1,1)\).
\end{theorem}

In particular, the logarithmic summability condition
in Theorem~\ref{thm:scale} cannot be replaced by
absolute summability.

After the preliminaries in Section~\ref{sec:general}, we prove
Theorems~\ref{mainorlicz} and~\ref{maxmain} in Section~\ref{sec:general-proofs},
Theorem~\ref{thm:scale} in Section~\ref{sec:scale-proof} and
Corollary~\ref{mainweak} in Section~\ref{sec:frequencies}.
Section~\ref{sec:comparisons} gives examples. In particular,
Proposition~\ref{relations} shows that neither condition in
\eqref{eq:fourier-definitions} implies the other, even for real even
kernels outside \(\mathcal C\). Section~\ref{sec:counterexample} is devoted
to the proof of Theorem~\ref{thm:counterexample}.

\section{Preliminaries}\label{sec:general}

Let \(\Omega\in L^1(S^{n-1})\) and \(f\in L^1(\R^n)\).
The integral defining \(T_{\Omega,r}f(x)\) converges absolutely
for all \(r>0\) and depends continuously on \(r\), for a.e. \(x\).

Lai's theorem \cite[Theorem~1.1 and (2.6)]{Lai}
gives, for \(b\in(L\log L)_0(S^1)\),
\begin{equation}\label{eq:lai-luxemburg}
	\|T_b^*f\|_{L^{1,\infty}}
	\le C\|b\|_{L\log L(S^1)}\|f\|_1.
\end{equation}

For an \(H^1(S^1)\) atom \(a\) on an arc \(I\), a direct
application of \eqref{eq:lai-luxemburg} gives
\(\|T_a^*\|_{L^1\to L^{1,\infty}}\lesssim\log(e+|I|^{-1})\).
We remove the logarithmic factor in the next lemma.
\begin{lemma}\label{affine}
	For every \(H^1(S^1)\) atom \(a\),
	\begin{equation}\label{eq:hardy-atom}
		\|T_a^*\|_{L^1\to L^{1,\infty}}
		+\|T_a^*\|_{L^2\to L^2}\le C.
	\end{equation}
	The same bounds hold for \(T_a\).
\end{lemma}

\begin{proof}
	Let \(a\) be an \(H^1(S^1)\) atom supported in an arc \(I\).
	After a rotation, assume that \(I\) is centered at \(e_1\).
	Set \(\delta=\min\{1,|I|\}\) and \(Bx=(x_1,\delta x_2)\).
Set \(\eta=B\theta/|B\theta|\) and define
\begin{equation}\label{eq:affine-angular}
	\widetilde a(\theta)=\delta |B\theta|^{-2}a(\eta).
\end{equation}
Since \(|\eta_2|\le\delta\) for \(\eta\in I\), we have
\(1\le |B\theta|^{-2}=\eta_1^2+\delta^{-2}\eta_2^2\le2\).
Thus \(\int_{S^1}\widetilde a\,\dd\sigma
=\int_{S^1}a\,\dd\sigma=0\) and
\(\|\widetilde a\|_\infty\le2\delta/|I|\le2\).

	For \(f\in L^1(\R^2)\), put \(g=f\circ B\).
	Then
	\[
	T_{a,r}f(Bx)=\int_{|Bz|>r}
	\frac{\widetilde a(z/|z|)}{|z|^2}g(x-z)\,\dd z.
	\]
	Since \(|z|/\sqrt2\le |Bz|\le |z|\) whenever
	\(z/|z|\in\supp\widetilde a\), we obtain
	\begin{equation}\label{eq:affine-annulus}
		|T_{a,r}f(Bx)-T_{\widetilde a,r}g(x)|
		\le\int_{r<|z|\le\sqrt2 r}
		\frac{|\widetilde a(z/|z|)|}{|z|^2}|g(x-z)|\,\dd z.
	\end{equation}
	Thus
	\[
	T_a^*f(Bx)\le T_{\widetilde a}^*g(x)+CM_{\rm HL}g(x),
	\]
where \(M_{\rm HL}\) is the Hardy--Littlewood maximal operator
on \(\R^2\). By \eqref{eq:lai-luxemburg} and the weak \((1,1)\)
bound for \(M_{\rm HL}\),
\[
\|T_a^*f\|_{L^{1,\infty}}
\le\delta\|T_{\widetilde a}^*g+CM_{\rm HL}g\|_{L^{1,\infty}}
\lesssim\delta\|g\|_1=\|f\|_1.
\]	
	The \(L^2\) bound follows from \cite[Theorem~1.2]{FanPan}
	since \(\|a\|_{H^1(S^1)}\lesssim1\).
	The bounds for \(T_a\) follow by density and
	\(|T_af|\le T_a^*f\).
\end{proof}

\begin{unnumberedremark}
	For later use in the proof of Theorem~\ref{maxmain}, note that
	\eqref{eq:affine-angular} and \eqref{eq:affine-annulus}
	remain valid for \(a\in L^1_0(S^1)\) supported in \(I\cup(-I)\),
	since \(|\eta_2|\le\delta/2\) on both arcs when \(\delta<1\).
	No cancellation on either arc separately is required.
\end{unnumberedremark}

We use the following lemma to combine weak \((1,1)\) estimates for
operators whose kernels are atoms or Littlewood--Paley pieces.
\begin{lemma}[{Stein and Weiss, see \cite[Lemma~4]{DemeterQuas}}]
	\label{sumlemma}
	Let \((G_\nu)_\nu\) be a sequence of measurable functions on \(\R^n\)
	and let \(d=(d_\nu)_\nu\) be a nonnegative sequence.
	If \(\|G_\nu\|_{L^{1,\infty}}\le d_\nu\) for every \(\nu\) and
	\(\logsum(d)<\infty\), then
	\begin{equation}\label{eq:weak-summation}
		\left\|\sum_\nu |G_\nu|\right\|_{L^{1,\infty}}
		\le C\logsum(d).
	\end{equation}
\end{lemma}
\begin{proof}
If all \(d_\nu=0\), the estimate is immediate. Omit the terms with
\(d_\nu=0\) and set \(D=\sum_\nu d_\nu\). For \(\lambda>0\), let
\(t_\nu=\lambda d_\nu/(4D)\). Outside
\(\bigcup_\nu\{|G_\nu|>\lambda\}\), we have
\[
 \sum_\nu |G_\nu|
 \le \lambda/4+\sum_\nu |G_\nu|\one_{\{t_\nu<|G_\nu|\le\lambda\}},
\]
since \(\sum_\nu t_\nu=\lambda/4\). By Chebyshev's inequality and
\(|\{|G_\nu|>t\}|\le d_\nu/t\),
\[
\begin{aligned}
 \lambda\big|\{x:\textstyle\sum_\nu|G_\nu(x)|>\lambda\}\big|
 &\le D+\frac43\sum_\nu
   \int_{\{t_\nu<|G_\nu|\le\lambda\}}|G_\nu|\\
 &\le D+\frac43\sum_\nu\left(d_\nu+
   \int_{t_\nu}^\lambda\frac{d_\nu}{t}\,\dd t\right)\\
 &\le D+\frac43\sum_\nu d_\nu\bigl[1+\log(4D/d_\nu)\bigr]
 \le C\logsum(d).
\end{aligned}
\]
Taking the supremum over \(\lambda>0\) proves \eqref{eq:weak-summation}.
\end{proof}

We record the properties of \(\logsum\) used below.

\begin{lemma}\label{lem:logsum}
Let \(c=(c_j)_{j\ge0}\) and \(d=(d_j)_{j\ge0}\) be nonnegative
summable sequences. Then \(\logsum(c)\le\logsum(d)\) if \(c_j\le d_j\)
for all \(j\). For any partition \((J_k)_k\) of the index set,
\begin{equation}\label{eq:log-group}
 D_k=\sum_{j\in J_k}d_j
 \quad\Longrightarrow\quad
 \logsum((D_k)_k)\le\logsum(d).
\end{equation}
For \((c,d)\),
\begin{equation}\label{eq:log-join}
 \logsum((c,d))\le(1+\log2)\bigl(\logsum(c)+\logsum(d)\bigr).
\end{equation}
If \(p_j>0\) and \(\sum_jp_j=1\), then
\begin{equation}\label{eq:log-weights}
 \logsum(d)\le\sum_jd_j\log(e/p_j).
\end{equation}
In particular,
\begin{equation}\label{eq:log-sum-weight}
 \logsum(d)\le C\sum_{j\ge0}\log(e+j)d_j.
\end{equation}
\end{lemma}

\begin{proof}
	Write \(D=\sum_jd_j\) and \(E=\sum_jc_j\).
	We may assume \(D,E>0\).
	Monotonicity follows from \(E\le D\) and the fact that
	\(t\log(eD/t)\) is increasing on \((0,D]\).
	For \eqref{eq:log-group}, use \(d_j\le D_k\) for \(j\in J_k\).
	
	Summing \(d_j\log(Dp_j/d_j)\le Dp_j-d_j\) gives
	\eqref{eq:log-weights}.
	Taking \(p_j=1/((j+1)(j+2))\) gives \eqref{eq:log-sum-weight}.
	Applying \eqref{eq:log-weights} to \((c,d)\) with weights
	\((c/(2E),d/(2D))\), we obtain
	\[
	\logsum((c,d))
	\le\logsum(c)+\logsum(d)+(D+E)\log2,
	\]
	which gives \eqref{eq:log-join}.
\end{proof}

\section{Endpoint estimates for maximal truncations}
\label{sec:general-proofs}

\subsection{Proof of Theorem~\ref{mainorlicz}}\label{sec:proof-orlicz}

	We may assume that \(A>0\) and \(\|f\|_1>0\).
	Let \(E\subset\R^2\) be measurable with \(0<|E|<\infty\).
	By dilation and multiplication by a constant, we may assume
	that \(|E|=\|f\|_1=1\). Set \(f_0=f\one_{\{|f|\le1\}}\) and
	\(f_k=f\one_{\{2^{k-1}<|f|\le2^k\}}\) for \(k\ge1\).
	Write \(d_k=\|f_k\|_1\) for \(k\ge0\).
	
	For any \(H^1(S^1)\) atom \(a\) and every \(k\) with \(d_k>0\),
	\eqref{eq:hardy-atom} gives
	\[
	\begin{aligned}
		\int_E T_a^*f_k
		&=\int_0^\infty |E\cap\{T_a^*f_k>t\}|\,\dd t\\
		&\le \int_0^\infty
		\min\left\{1,\frac{Cd_k}{t},\frac{C2^kd_k}{t^2}\right\}\,\dd t\\
		&\le Cd_k\bigl(1+k+\log(1/d_k)\bigr).
	\end{aligned}
	\]
	Here we used \(\|f_k\|_2^2\le 2^kd_k\) and split the integral
	at \(d_k\) and \(2^k\). Since \(\sum_{k\ge0}d_k=1\),
	\eqref{eq:log-weights} with \(p_k=2^{-k-1}\) gives
	\[
	\sum_{d_k>0}d_k\log(1/d_k)
	\le (\log 2)\sum_{k\ge0}(k+1)d_k.
	\]
	
	Choose an atomic decomposition \(\Omega=\sum_\nu c_\nu a_\nu\)
	with \(\sum_\nu |c_\nu|\le CA\). Since
	\(\sum_\nu |c_\nu||a_\nu|\in L^1(S^1)\) and \(\sum_k|f_k|=|f|\),
	we obtain
	\begin{equation}\label{equa:aaa}
		\begin{aligned}
			\int_E T_\Omega^*f
			&\le \sum_{\nu,k}|c_\nu|\int_E T_{a_\nu}^*f_k\\
			&\le CA\sum_{k\ge0}(1+k)d_k
			\le CA\int_{\R^2}|f(x)|\log(e+|f(x)|)\,\dd x.
		\end{aligned}
	\end{equation}
	Applying \eqref{equa:aaa} to \(|E|^{-1/2}E\) and
	\(|E|f(|E|^{1/2}\,\cdot)/\|f\|_1\) gives \eqref{eq:general-local}.
	
	Let \(E_\lambda=\{x:T_\Omega^*f(x)>\lambda\}\) and
	\(m=|E_\lambda\cap B(0,R)|\). If \(m>0\), set \(s=\lambda m/(A\|f\|_1)\).
	Applying \eqref{eq:general-local} to \(E_\lambda\cap B(0,R)\) and using
	\(\log(e+su)\le\log(e+u)+\log^+s\) with \(u=A|f|/\lambda\) gives
	\[
	\begin{aligned}
		\lambda m
		&\le CA\int_{\R^2}|f(x)|\log\!\left(e+\frac{A|f(x)|}{\lambda}\right)\dd x
		+CA\|f\|_1\log^+s\\
		&\le C\lambda\int_{\R^2}\Phi(A|f(x)|/\lambda)\,\dd x
		+\frac{\lambda m}{2}.
	\end{aligned}
	\]
	Letting \(R\to\infty\) gives \eqref{eq:general-modular}.
By \eqref{eq:general-modular} and density, the principal value
\(T_\Omega f\) exists almost everywhere for every
\(f\in L\log L(\R^2)\).
The estimates for \(T_\Omega\) follow from
\(|T_\Omega f|\le T_\Omega^*f\).
\qed

\begin{samepage}
\begin{remark}\label{rem:local-sharp}
The exponent of the logarithm in \eqref{eq:general-local} is sharp.
Take \(E=B(0,1)\) and \(f_\epsilon=(\pi\epsilon^2)^{-1}\one_{B(0,\epsilon)}\).
Let \(R_1\) be the first Riesz transform, with kernel \(K_1(x)=cx_1/|x|^3\).
If \(4\epsilon\le |x|\le1\) and \(|x_1|\ge |x|/2\), then
\(K_1(x-y)\) has constant sign and \(|K_1(x-y)|\gtrsim |x|^{-2}\)
for \(|y|<\epsilon\). Hence
\[
 \int_E R_1^*f_\epsilon
 \ge \int_E |R_1f_\epsilon|
 \gtrsim\int_{4\epsilon}^1\frac{\dd r}{r}
 \gtrsim\log(1/\epsilon).
\]
Since \(\|f_\epsilon\|_1=1\), for \(0\le\gamma<1\) we have
\[
 \int_{\R^2}|f_\epsilon|\log^\gamma(e+|E||f_\epsilon|)
 =\log^\gamma(e+\epsilon^{-2})=o(\log(1/\epsilon))
\]
as \(\epsilon\to0+\).
\end{remark}
\end{samepage}

\subsection{Proof of Theorem~\ref{maxmain}}\label{sec:proof-maxmain}

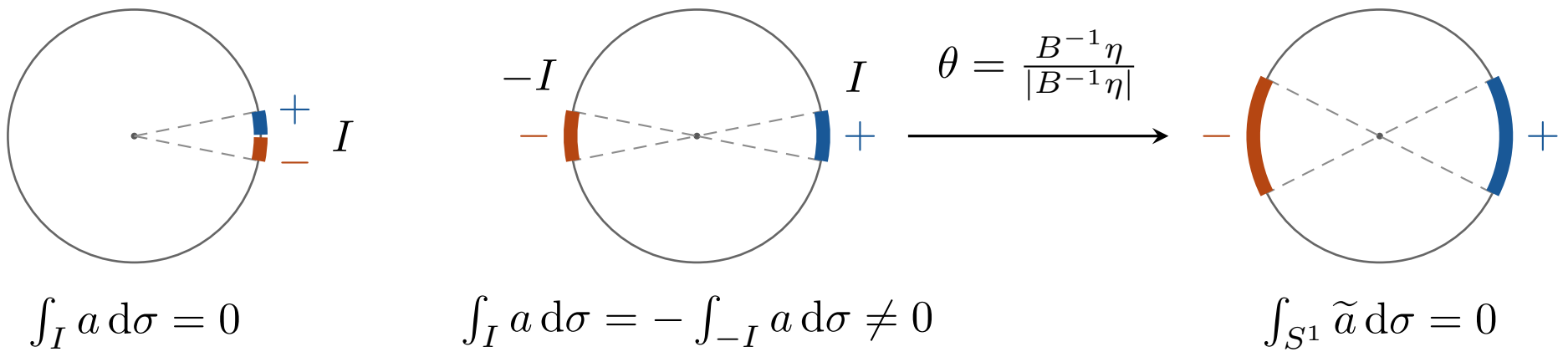
\begin{figure}[!htb]
	\centering
	\definecolor{arcpositive}{RGB}{25,88,151}
	\definecolor{arcnegative}{RGB}{181,70,18}
	\begin{tikzpicture}[x=1cm,y=1cm,font=\small,
		posarc/.style={draw=arcpositive,line width=3.1pt},
		negarc/.style={draw=arcnegative,line width=3.1pt},
		ray/.style={draw=black!45,line width=.4pt,densely dashed}]
		\pgfmathsetmacro{\wideangle}{atan(tan(11.25)/(pi/8))}
		\foreach \x in {0,4.45,9.85}{
			\draw[black!60,line width=.5pt] (\x,0) circle (1);
			\fill[black!65] (\x,0) circle (.75pt);
		}
		\begin{scope}
			\foreach \t in {-11.25,11.25} \draw[ray] (0,0)--(\t:1);
			\draw[posarc] (.6:1) arc (.6:11.25:1);
			\draw[negarc] (-.6:1) arc (-.6:-11.25:1);
			\node[arcpositive] at (1.27,.21) {\(+\)};
			\node[arcnegative] at (1.27,-.21) {\(-\)};
			\node at (1.65,0) {\(I\)};
			\node at (0,-1.48) {\(\int_I a\dd\sigma=0\)};
		\end{scope}
		\foreach \x/\t in {4.45/11.25,9.85/\wideangle}{
			\begin{scope}[shift={(\x,0)}]
				\foreach \s in {0,180}{
					\draw[ray] (\s-\t:1)--(0,0)--(\s+\t:1);
				}
				\draw[posarc] (-\t:1) arc (-\t:\t:1);
				\draw[negarc] (180-\t:1) arc (180-\t:180+\t:1);
				\node[arcpositive] at (1.29,0) {\(+\)};
				\node[arcnegative] at (-1.29,0) {\(-\)};
			\end{scope}
		}
		\node at (5.71,.47) {\(I\)};
		\node at (3.12,.47) {\(-I\)};
		\node at (4.45,-1.48)
		{\(\int_I a\dd\sigma=-\int_{-I}a\dd\sigma\ne0\)};
		\draw[->,>=stealth,line width=.6pt] (6.12,0)--(8.18,0)
		node[midway,above=4pt] {\(\theta=\frac{B^{-1}\eta}{|B^{-1}\eta|}\)};
		\node at (9.85,-1.48) {\(\int_{S^1}\widetilde a\dd\sigma=0\)};
	\end{tikzpicture}
	\caption{An \(H^1(S^1)\) atom (left), a \(\mathcal C\) atom \(a\) (center)
		and its transform \(\widetilde a\) (right).}
	\label{fig:paired-arcs}
\end{figure}

Let \(a\) be a \(\mathcal C\) atom supported in \(I\cup(-I)\).
For \(f\in L^1(\R^2)\), we first prove
\begin{equation}\label{eq:paired-atom}
	\|T_a^*f\|_{L^{1,\infty}}\le C\|f\|_1.
\end{equation}
We use the notation from the proof of Lemma~\ref{affine}, with
\(g=f\circ B\) (see Figure~\ref{fig:paired-arcs}).

By \eqref{eq:affine-angular}, \(\int_{S^1}\widetilde a\dd\sigma=0\)
and \(|\widetilde a(\theta)|\le 2\delta|a(\eta)|\).
Since \(\delta\le |I|\), \eqref{eq:paired-local} gives
\[
\int_{S^1}|\widetilde a|\log(e+|\widetilde a|/2)\dd\sigma
\le\int_{S^1}|a|\log(e+|I|\,|a|)\dd\sigma\le1.
\]
In \eqref{eq:affine-annulus}, write
\(|\widetilde a|=b+\|\widetilde a\|_1/(2\pi)\).
Then \(\int_{S^1}b\dd\sigma=0\) and
\(\|\widetilde a\|_{L\log L}+\|b\|_{L\log L}\lesssim1\).
It follows that
\begin{equation}\label{eq:paired-error}
	\begin{aligned}
		|T_{a,r}f(Bx)-T_{\widetilde a,r}g(x)|
		&\le |T_{b,r}(|g|)(x)-T_{b,\sqrt2 r}(|g|)(x)|
		+C M_{\rm HL}g(x)\\
		&\le 2T_b^*(|g|)(x)+C M_{\rm HL}g(x).
	\end{aligned}
\end{equation}
We apply \eqref{eq:lai-luxemburg} to \(\widetilde a\) and \(b\).
By \eqref{eq:paired-error} and the weak \((1,1)\) bound for \(M_{\rm HL}\),
\[
\|T_a^*f\|_{L^{1,\infty}}
=\delta\|(T_a^*f)\circ B\|_{L^{1,\infty}}
\lesssim\delta\|g\|_1=\|f\|_1.
\]
This proves \eqref{eq:paired-atom}.

Let \(\Omega=\sum_\nu c_\nu a_\nu\) be a decomposition in \(\mathcal C\).
By \eqref{eq:paired-atom} and \eqref{eq:weak-summation},
\[
\|T_\Omega^*f\|_{L^{1,\infty}}
\le\left\|\sum_\nu |c_\nu|T_{a_\nu}^*f\right\|_{L^{1,\infty}}
\lesssim\logsum((|c_\nu|)_\nu)\|f\|_1.
\]
Taking the infimum gives \eqref{eq:paired-maximal}.
By density, \(T_\Omega f\) exists almost everywhere.

As noted before Theorem~\ref{maxmain}, for \(h\in\mathcal A\)
and \(o\in B_{\rm odd}\) we have
\begin{equation}\label{eq:paired-inclusions}
	\|h\|_{\mathcal C}\le 2\|h\|_{\mathcal A},\quad
	\|o\|_{\mathcal C}\le 2\|o\|_{B_\infty^{\mathrm{TW}}}.
\end{equation}
Thus \eqref{eq:paired-maximal} and \eqref{eq:paired-inclusions}
give \eqref{eq:atomic-maximal} and \eqref{eq:odd-maximal}.

Let \(\Omega=g+h+o\) be as in \eqref{eq:maximal-sum-space}.
Then \(\int_{S^1}g\dd\sigma=0\). Taking \(I=S^1\) in
\eqref{eq:paired-local} gives \(\|g\|_{\mathcal C}\le2\pi\|g\|_{L\log L}\).
By \eqref{eq:log-join} and \eqref{eq:paired-inclusions},
\begin{equation}\label{eq:paired-sum}
	\|\Omega\|_{\mathcal C}
	\lesssim\|g\|_{L\log L}+\|h\|_{\mathcal A}+\|o\|_{B_\infty^{\mathrm{TW}}}.
\end{equation}
Combining \eqref{eq:paired-maximal} with \eqref{eq:paired-sum}
gives \eqref{eq:maximal-sum-space}.\qed

\section{Summation according to arc length}\label{sec:scale-proof}

For atoms supported on arcs of comparable lengths, we use a separate
Calder\'on--Zygmund decomposition for each direction, as in Stefanov
\cite{Stefanov}. We first estimate the bad functions for one direction.

\subsection{An estimate in one direction}\label{sec:one-direction}
After a rotation and a dilation in the second coordinate,
the kernel is supported
in the cone \(z_1>0\), \(|z_2|\le 2z_1\).
Since \(z_1\asymp |z|\) on this cone, we decompose the kernel
dyadically in \(z_1\).

Let \(\beta\in C_c^\infty((1/2,2))\) be real-valued and let
\(h\in L^1(\R)\) be supported in \([-2,2]\).
For \(j\in\mathbb Z\), set
\begin{equation}\label{eq:one-direction-kernel}
 L_j(z)=\one_{\{z_1>0\}}
 \frac{\beta(2^{-j}z_1)}{z_1^2}h(z_2/z_1).
\end{equation}
Putting \(z=(r,rt)\), we obtain
\begin{equation}\label{eq:one-direction-l1}
 \|L_j\|_1=\|h\|_1\int_0^\infty|\beta(r)|\,\frac{\dd r}{r}
 \lesssim\|h\|_1.
\end{equation}

Let \(Q\) range over finitely many pairwise disjoint squares with sides
parallel to the axes and side lengths \(\ell(Q)\in2^{\mathbb Z}\).
Suppose that \(\supp b_Q\subset Q\), \(\int_Q b_Q=0\) and
\(\|b_Q\|_1\le\mu|Q|\) for some \(\mu>0\) and all \(Q\).
Set \(B_i=\sum_{\ell(Q)=2^i}b_Q\).
In the next lemma, the decay in \(s\) comes from \(\int_Q b_Q=0\).

The following estimate is a variant of
\cite[(9)]{Stefanov}.
\begin{lemma}\label{lem:one-direction}
	Suppose in addition that \(h\in L^\infty(\R)\).
	Then for every integer \(s\ge1\) and every finite \(\mathcal J\subset\mathbb Z\),
	\begin{equation}\label{eq:fixed-square}
		\left\|\sum_{j\in\mathcal J}L_j*B_{j-s}\right\|_2^2
		\lesssim (1+s)2^{-s}\mu\|h\|_\infty^2\sum_Q\|b_Q\|_1.
	\end{equation}
	The constant depends only on \(\beta\). No cancellation of \(h\) is required.
\end{lemma}

\begin{proof}
	Following Stefanov \cite[pp.~8--11]{Stefanov}, we use the
	\(TT^*\) argument of Christ and Rubio de Francia \cite{ChristRubio}.
	Put \(\widetilde L_j(z)=\overline{L_j(-z)}\).
	Expanding the square in \eqref{eq:fixed-square}, we obtain 
	\[
	\left\|\sum_{j\in\mathcal J}L_j*B_{j-s}\right\|_2^2
	\le 2\sum_{j\in\mathcal J}\|B_{j-s}\|_1
	\sup_x\sum_{i\le j}|(\widetilde L_j*L_i*B_{i-s})(x)|.
	\]
	By translation and dilation, we may take \(x=0\) and \(j=0\) in the inner sum.
	Since \(\sum_j\|B_{j-s}\|_1\le\sum_Q\|b_Q\|_1\), it suffices to prove
	\begin{equation}\label{eq:one-direction-sum}
		\sum_{i\le0}\sum_{\ell(Q)=2^{i-s}}
		\left|\int_Q b_Q(z)(\widetilde L_0*L_i)(-z)\dd z\right|
		\lesssim (1+s)2^{-s}\mu\|h\|_\infty^2.
	\end{equation}
	
	For \(i\le0\), \(\supp L_i\subset B(0,2\sqrt5)\) and \(\ell(Q)=2^{i-s}\le1/2\).
	We may therefore restrict the sum in \eqref{eq:one-direction-sum}
	to \(Q\subset B(0,10)\).
	By \eqref{eq:one-direction-kernel}, with \(y=(r,rt)\) and \(w=r+z_1\),
	\begin{equation}\label{eq:cross-kernel}
		\begin{aligned}
			(\widetilde L_0*L_i)(-z)
			&=\int_{\R^2}\overline{L_0(y+z)}L_i(y)\dd y
			=\int_{-2}^2 h(t)F_i(z,t)\dd t,\\
			F_i(z,t)&=\int_{\max\{0,u\}}^\infty
			\overline{h(t+v/w)}\,
			\frac{\beta(w)\beta(2^{-i}(w-u))}{w^2(w-u)}\dd w,
		\end{aligned}
	\end{equation}
	where \(u=z_1\) and \(v=z_2-tz_1\).
	Since \(\int_Q b_Q=0\), for every \(z\in Q\),
	\[
	\begin{aligned}
		\left|\int_Q b_Q(y)F_i(y,t)\dd y\right|
		&=\left|\int_Q b_Q(y)\bigl(F_i(y,t)-F_i(z,t)\bigr)\dd y\right|\\
		&\le\mu|Q|\sup_{y\in Q}|F_i(y,t)-F_i(z,t)|.
	\end{aligned}
	\]
	We claim that for a.e. \(t\in[-2,2]\),
	\begin{equation}\label{eq:cross-osc}
		\sup_{y\in Q}|F_i(y,t)-F_i(z,t)|
		\lesssim\|h\|_\infty\frac{2^{-s}}{2^{-s}+|z_2-tz_1|}
		\quad(z\in Q).
	\end{equation}
	
	On the support of the integrand in \eqref{eq:cross-kernel},
	\(w\asymp1\) and \(w-u\asymp2^i\).
	Thus \(|F_i|\lesssim\|h\|_\infty\), which gives \eqref{eq:cross-osc}
	when \(|v|\le6\cdot2^{-s}\).
	
	Suppose \(|v|>6\cdot2^{-s}\). Then
	\(|y_2-ty_1-v|\le3\ell(Q)<|v|/2\) for \(y\in Q\).
For \(v\ne0\), setting \(w=|v|r\) in \eqref{eq:cross-kernel} gives
\[
\begin{aligned}
	v\partial_v F_i(z,t)
	&=\int_{\max\{0,u\}}^\infty
	\overline{h(t+v/w)}\,
	\partial_w\left[
	\frac{\beta(w)\beta(2^{-i}(w-u))}{w(w-u)}
	\right]\dd w,\\
	|\partial_u F_i|+|v\partial_v F_i|
	&\lesssim\|h\|_\infty
	\int_{w-u\asymp2^i}2^{-2i}\dd w
	\lesssim 2^{-i}\|h\|_\infty.
\end{aligned}
\]
	By the mean value theorem and \(|v|\lesssim1\),
	\[
	|F_i(y,t)-F_i(z,t)|
	\lesssim\|h\|_\infty\,\ell(Q)2^{-i}(1+|v|^{-1})
	\lesssim\|h\|_\infty\frac{2^{-s}}{|v|}.
	\]
	This proves \eqref{eq:cross-osc}.
	
We average \eqref{eq:cross-osc} over \(Q\).
Since the squares are disjoint, we obtain
	\[
	\begin{aligned}
		\sum_{i\le0}\sum_{\ell(Q)=2^{i-s}}
		\left|\int_Q b_Q(y)F_i(y,t)\dd y\right|
		&\lesssim\mu\|h\|_\infty
		\int_{|z|\le10}\frac{2^{-s}}{2^{-s}+|z_2-tz_1|}\dd z\\
		&\lesssim (1+s)2^{-s}\mu\|h\|_\infty.
	\end{aligned}
	\]
	By \eqref{eq:cross-kernel} and \(\|h\|_1\le4\|h\|_\infty\),
	this gives \eqref{eq:one-direction-sum} and hence
	\eqref{eq:fixed-square}.
\end{proof}

\subsection{An \texorpdfstring{\(L^2\)}{L2} estimate for separated directions}\label{sec:directions}

As in \cite[Section~4]{Stefanov}, we use the separation of the
directions to sum the squares of the multipliers. For \(e=(x,y)\in S^1\), write \(e^\perp=(-y,x)\).

 \begin{lemma}\label{lem:directions}
 	Let \(0<d\le1\) and let \(e_1,\ldots,e_N\in S^1\) satisfy
 	\(\dist(e_\nu,e_\mu)\ge d/2\) for \(\nu\ne\mu\).
 	For \(\xi\in\R^2\setminus\{0\}\), set
 	\(u_\nu=\xi\cdot e_\nu\) and \(v_\nu=d\,\xi\cdot e_\nu^\perp\).
 	Then
 	\begin{subequations}
 		\begin{equation}\label{eq:direction-square}
 			\sum_{\nu=1}^N\frac{v_\nu^2}{u_\nu^2+v_\nu^2}\lesssim1.
 		\end{equation}
 		Moreover, for \(G_1,\ldots,G_N\in W^{1,2}(\R^2)\),
 		\begin{equation}\label{eq:separated-derivatives}
 			\left\|\sum_{\nu=1}^N d\,\partial_{e_\nu^\perp}G_\nu\right\|_2^2
 			\lesssim\sum_{\nu=1}^N
 			\left(\|\partial_{e_\nu}G_\nu\|_2^2+
 			d^2\|\partial_{e_\nu^\perp}G_\nu\|_2^2\right).
 		\end{equation}
 	\end{subequations}
 \end{lemma}

\begin{proof}
For \eqref{eq:direction-square}, let \(\alpha_\nu\) be the arc distance
from \(e_\nu\) to the nearer of the two unit vectors perpendicular to
\(\xi\). Then
\[
 \frac{v_\nu^2}{u_\nu^2+v_\nu^2}
 =\frac{d^2\cos^2\alpha_\nu}
 {\sin^2\alpha_\nu+d^2\cos^2\alpha_\nu}
 \lesssim (1+\alpha_\nu/d)^{-2}.
\]
By separation, \(\#\{\nu:\ell d\le\alpha_\nu<(\ell+1)d\}\lesssim1\)
for each integer \(\ell\ge0\).
Summing \((1+\ell)^{-2}\) gives \eqref{eq:direction-square}.

By the Cauchy--Schwarz inequality and \eqref{eq:direction-square},
\[
 \left|\sum_\nu v_\nu\widehat G_\nu\right|^2
 \le\left(\sum_\nu\frac{v_\nu^2}{u_\nu^2+v_\nu^2}\right)
 \sum_\nu (u_\nu^2+v_\nu^2)|\widehat G_\nu|^2
 \lesssim\sum_\nu (u_\nu^2+v_\nu^2)|\widehat G_\nu|^2.
\]
Now \eqref{eq:separated-derivatives} follows from Plancherel's theorem.
\end{proof}

\subsection{A weak \texorpdfstring{\((1,1)\)}{(1,1)} estimate for sums of atoms at a fixed scale}\label{sec:same-scale}

	\begin{proposition}\label{equal}
		Let \(a_1,\ldots,a_N\) be atoms of \(\mathcal A_{\rm sc}^{\Phi}\)
		supported on arcs \(I_1,\ldots,I_N\), respectively.
		Suppose that either \(|I_i|>1/2\) for all \(i\), or
		\(2^{-k-1}<|I_i|\le 2^{-k}\) for all \(i\) and some integer \(k\ge1\).
		Then for any scalars \(c_1,\ldots,c_N\) and any \(f\in L^1(\R^2)\),
		\begin{equation}\label{eq:same-scale}
			\norm{T_{\sum_{i=1}^N c_i a_i}f}_{\WL}
			\le C\norm f_1\sum_{i=1}^N|c_i|.
		\end{equation}
		The constant \(C\) is independent of \(N\), the lengths of the arcs
		and their overlap.
	\end{proposition}

	\begin{proof}
		Write \(\Omega=\sum_{i=1}^N c_i a_i\) and
		\(D=\sum_{i=1}^N|c_i|\).
		If \(|I_i|>1/2\) for all \(i\), then
		\[
		\int_{S^1}\Phi(|a_i|/2)\,\dd\sigma
		\le\frac12\int_{I_i}|a_i|\log(e+|I_i|\,|a_i|)\,\dd\sigma
		\le\frac12.
		\]
		Hence \(\|\Omega\|_{L\log L(S^1)}\le 2D\), and
		\eqref{eq:same-scale} follows from \eqref{eq:lai-luxemburg}.

		We now assume that \(2^{-k-1}<|I_i|\le 2^{-k}\) for some
		\(k\ge1\) and all \(i\).
		We first prove \eqref{eq:same-scale} for \(f\in C_c^\infty(\R^2)\).

		\smallskip
		\noindent\emph{Step 1. Separation of the directions.}
		To obtain the separation required in Lemma~\ref{lem:directions},
		we group the atoms according to the centers of their supporting
		arcs. This grouping preserves cancellation and the sum of the
		absolute values of the coefficients, while the local \(L\log L\)
		bound remains uniform.

		We partition \(S^1\) into \(\lceil 2^{k+1}\pi\rceil\) half-open
		arcs \(J_\nu\) of equal length.
		Let \(\theta_i\) and \(e_\nu\) be the centers of \(I_i\) and
		\(J_\nu\), respectively. Set \(p_\nu=\sum_{i:\,\theta_i\in J_\nu}|c_i|\).
		For \(p_\nu>0\), let
		\[
		\widetilde a_\nu=\frac1{p_\nu}
		\sum_{i:\,\theta_i\in J_\nu}c_i a_i.
		\]
		Here and below we sum only over \(\nu\) with \(p_\nu>0\).
		Then \(\Omega=\sum_\nu p_\nu\widetilde a_\nu\),
		\(\sum_\nu p_\nu=D\) and \(\int_{S^1}\widetilde a_\nu\,\dd\sigma=0\).
		Since \(2^{-k-1}\le |J_\nu|\le 2^{-k}\), we have
		\(\dist(e_\nu,e_\mu)\ge 2^{-k-1}\) for \(\nu\ne\mu\).
		Moreover, for \(\theta\in I_i\) and \(\theta_i\in J_\nu\),
		\[
		\dist(\theta,e_\nu)
		\le\dist(\theta,\theta_i)+\dist(\theta_i,e_\nu)
		\le\frac{|I_i|+|J_\nu|}{2}\le 2^{-k}.
		\]
		Thus \(\supp\widetilde a_\nu\subset
		\{\theta\in S^1:\dist(\theta,e_\nu)\le 2^{-k}\}\).
		By convexity and \(2^{-k}<2|I_i|\),
		\begin{align*}
			&\int_{S^1}|\widetilde a_\nu|
			\log(e+2^{-k}|\widetilde a_\nu|)\,\dd\sigma\\
			&\quad\le\frac1{p_\nu}
			\sum_{i:\,\theta_i\in J_\nu}|c_i|
			\int_{I_i}|a_i|\log(e+2^{-k}|a_i|)\,\dd\sigma\\
			&\quad\le\frac1{p_\nu}
			\sum_{i:\,\theta_i\in J_\nu}|c_i|
			\left(\int_{I_i}|a_i|\log(e+|I_i|\,|a_i|)\,\dd\sigma
			+\|a_i\|_1\log2\right)\\
			&\quad\le 1+\log2.
		\end{align*}

		\smallskip
		\noindent\emph{Step 2. A change of variables and dyadic decomposition.}
		To apply Lemma~\ref{lem:one-direction}, we use the change of variables
		\(x=M_\nu z=z_1e_\nu+2^{-k}z_2e_\nu^\perp\).
		Let \(V_\nu(t)=M_\nu(1,t)\) and set
		\[
		h_\nu(t)=\frac{2^{-k}}{1+2^{-2k}t^2}
		\widetilde a_\nu\left(\frac{V_\nu(t)}{|V_\nu(t)|}\right).
		\]
		By Step~1 and the change of variables
		\(\theta=V_\nu(t)/|V_\nu(t)|\), we have
		\(\supp h_\nu\subset[-2,2]\), \(\int_\R h_\nu(t)\,\dd t=0\) and
		\begin{equation}\label{eq:direction-size}
			\int_\R\Phi(|h_\nu(t)|)\,\dd t
			\le\int_{S^1}|\widetilde a_\nu|
			\log(e+2^{-k}|\widetilde a_\nu|)\,\dd\sigma
			\le 1+\log2.
		\end{equation}

		Choose a nonnegative \(\beta\in C_c^\infty((1/2,2))\) such that
		\(\sum_{j\in\mathbb Z}\beta(2^{-j}r)=1\) for \(r>0\).
		For \(h\in L^1(\R)\) supported in \([-2,2]\), set
		\(K_{\nu,j}[h](M_\nu z)=2^k L_j(z)\), where \(L_j\) is given
		by \eqref{eq:one-direction-kernel}.
		Since \(M_\nu(r,rt)=rV_\nu(t)\) and \(\det M_\nu=2^{-k}\),
		we have
		\begin{equation}\label{eq:direction-layer}
			K_{\nu,j}[h]*f(x)
			=\int_{-2}^2 h(t)\int_0^\infty
			\beta(2^{-j}r)f(x-rV_\nu(t))\,\frac{\dd r}{r}\,\dd t.
		\end{equation}

Since \(1\le |V_\nu(t)|\le\sqrt2\) for \(|t|\le2\), we have
\[
\lim_{\epsilon\to0+}
\int_{\epsilon/|V_\nu(t)|}^{\epsilon}
f(x-rV_\nu(t))\,\frac{\dd r}{r}
=f(x)\log|V_\nu(t)|
\]
uniformly in \(|t|\le2\).
By the cancellation of \(h_\nu\),
\(\int_{-2}^2 h_\nu(t)f(x-rV_\nu(t))\,\dd t=O(r)\)
as \(r\to0+\), and the integral vanishes for sufficiently
large \(r\) since \(f\in C_c^\infty(\R^2)\).
Hence, 
\begin{equation}\label{eq:radius-change}
	T_\Omega f(x)
	=\lim_{J\to\infty}\sum_\nu p_\nu
	\sum_{|j|\le J}K_{\nu,j}[h_\nu]*f(x)
	+f(x)\sum_\nu p_\nu
	\int_{-2}^2 h_\nu(t)\log|V_\nu(t)|\,\dd t.
\end{equation}
By \eqref{eq:direction-size}, \(\|h_\nu\|_1\lesssim1\).
Thus the second term on the right-hand side of
\eqref{eq:radius-change} is bounded in absolute value by
\(CD|f(x)|\).
By Fatou's lemma, to prove \eqref{eq:same-scale}
it suffices to show that
\begin{equation}\label{eq:finite-layers}
	\left\|\sum_\nu p_\nu\sum_{j\in\mathcal J}
	K_{\nu,j}[h_\nu]*f\right\|_{\WL}
	\le CD\|f\|_1
\end{equation}
for every finite \(\mathcal J\subset\mathbb Z\), with \(C\)
independent of \(\mathcal J\).

	\smallskip
	\noindent\emph{Step 3. Calder\'on--Zygmund decomposition.}
	Fix \(\lambda>0\) and a finite \(\mathcal J\subset\mathbb Z\).
	For each \(\nu\), we decompose \(f\) at height \(\mu_\nu=\lambda/p_\nu\)
	using the rectangles \(Q=M_\nu P\), where \(P\) is a dyadic square
	in \(\R^2\). Let \(Q\) run over the maximal such rectangles for which
	\(|Q|^{-1}\int_Q|f|>\mu_\nu\). For each \(\nu\), these rectangles are
	pairwise disjoint and satisfy \(\mu_\nu<|Q|^{-1}\int_Q|f|\le4\mu_\nu\)
	and \(\sum_Q|Q|\le\mu_\nu^{-1}\|f\|_1\).
	Let \(f_Q=|Q|^{-1}\int_Q f\) and \(b_{\nu,Q}=(f-f_Q)\one_Q\).
	Writing \(f=g_\nu+\sum_Q b_{\nu,Q}\), we have
	\begin{equation}\label{eq:direction-cz}
		\|g_\nu\|_2^2\le\|g_\nu\|_\infty\|g_\nu\|_1\le4\mu_\nu\|f\|_1.
	\end{equation}
	Moreover, \(\int_Q b_{\nu,Q}=0\), \(\|b_{\nu,Q}\|_1\le8\mu_\nu|Q|\) and
	\begin{equation}\label{eq:direction-bad}
		\sum_Q\|b_{\nu,Q}\|_1\le2\sum_Q\int_Q|f|\le2\|f\|_1.
	\end{equation}

	\smallskip
	\noindent\emph{Step 4. The \(L^2\) estimate for the good part.}
	For \(\xi\ne0\), write \(u=u_\nu=\xi\cdot e_\nu\) and
	\(v=v_\nu=2^{-k}\xi\cdot e_\nu^\perp\).
	Let \(H(w)=\int_0^\infty\beta(r)e^{-irw}\,\dd r/r\).
	By \eqref{eq:direction-layer} and \(\int_\R h_\nu=0\),
	the Fourier multiplier \(m_{\nu,j}\) of \(K_{\nu,j}[h_\nu]\) satisfies
	\begin{align*}
		m_{\nu,j}(\xi)
		&=\int_{-2}^2 h_\nu(t)H(2^j(u+vt))\,\dd t\\
		&=\int_{-2}^2 h_\nu(t)
		\big[H(2^j(u+vt))-H(2^ju)\big]\,\dd t.
	\end{align*}
	To apply \eqref{eq:direction-square}, we first show that
	\begin{equation}\label{eq:direction-multiplier}
		\sum_{j\in\mathbb Z}|m_{\nu,j}(\xi)|
		\lesssim\frac{|v|}{(u^2+v^2)^{1/2}}.
	\end{equation}
	
	If \(|u|>4|v|\), then
	\(|u+\tau vt|\ge |u|/2\) for \(|t|\le2\) and \(0\le\tau\le1\).
	Since \(|H'(w)|\lesssim(1+|w|)^{-2}\) and \(\|h_\nu\|_1\lesssim1\),
	the mean value theorem gives
	\[
	\sum_j|m_{\nu,j}(\xi)|
	\lesssim\sum_j\frac{2^j|v|}{(1+2^j|u|)^2}
	\lesssim\frac{|v|}{|u|}.
	\]
	
	Suppose now that \(|u|\le4|v|\). Then \(v\ne0\) and it suffices
	to show that \(\sum_j|m_{\nu,j}(\xi)|\lesssim1\).
	Since \(H'\) is bounded,
	\(\sum_{2^j|v|\le1}|m_{\nu,j}(\xi)|
	\lesssim\sum_{2^j|v|\le1}2^j|v|\lesssim1\).
	For \(2^j|v|>1\), we split the integral defining \(m_{\nu,j}\)
	at \(|h_\nu(t)|=(2^j|v|)^{1/2}\).
	Since \(\int_\R|H(2^j(u+vt))|\,\dd t=\|H\|_1/(2^j|v|)\),
	\[
	|m_{\nu,j}(\xi)|
	\lesssim (2^j|v|)^{-1/2}
	+\int_{\{|h_\nu(t)|>(2^j|v|)^{1/2}\}}|h_\nu(t)|\,\dd t.
	\]
	Summing in \(j\) and using \eqref{eq:direction-size}, we obtain
	\begin{align*}
		\sum_{2^j|v|>1}|m_{\nu,j}(\xi)|
		&\lesssim 1+\int_{-2}^2 |h_\nu(t)|
		\sum_{1<2^j|v|<|h_\nu(t)|^2}1\,\dd t\\
		&\lesssim 1+\int_{-2}^2\Phi(|h_\nu(t)|)\,\dd t\lesssim1.
	\end{align*}
	This proves \eqref{eq:direction-multiplier}.
	
	By the Cauchy--Schwarz inequality, \eqref{eq:direction-multiplier}
	and \eqref{eq:direction-square} with \(d=2^{-k}\),
	\begin{align*}
		\left|\sum_\nu p_\nu\widehat g_\nu(\xi)
		\sum_{j\in\mathcal J}m_{\nu,j}(\xi)\right|^2
		&\lesssim\left(\sum_\nu\frac{v_\nu^2}{u_\nu^2+v_\nu^2}\right)
		\sum_\nu p_\nu^2|\widehat g_\nu(\xi)|^2\\
		&\lesssim\sum_\nu p_\nu^2|\widehat g_\nu(\xi)|^2.
	\end{align*}
	Thus, by Plancherel's theorem and \eqref{eq:direction-cz},
	\begin{equation}\label{eq:direction-good}
		\begin{aligned}
			\left\|\sum_\nu p_\nu\sum_{j\in\mathcal J}
			K_{\nu,j}[h_\nu]*g_\nu\right\|_2^2
			&\lesssim\sum_\nu p_\nu^2\|g_\nu\|_2^2\\
			&\lesssim\sum_\nu p_\nu^2\mu_\nu\|f\|_1
			=\lambda D\|f\|_1.
		\end{aligned}
	\end{equation}
	
	\smallskip
	\noindent\emph{Step 5. Decomposition of the bad part.}
	Let \(E=\bigcup_\nu\bigcup_Q20Q\). By Step~3,
	\(|E|\lesssim\sum_\nu\mu_\nu^{-1}\|f\|_1=D\|f\|_1/\lambda\).
	For \(Q=M_\nu P\), let \(\ell(Q)=\ell(P)\) and set
	\(B_{\nu,i}=\sum_{\ell(Q)=2^i}b_{\nu,Q}\).
	If \(2^j\le\ell(Q)\), then by \eqref{eq:direction-layer},
	\[
	\supp(K_{\nu,j}[h_\nu]*b_{\nu,Q})
	\subset M_\nu\big(\overline P+2^j[-4,4]^2\big)
	\subset20Q.
	\]
	Thus for a.e. \(x\notin E\), writing \(s=j-i\) gives
	\begin{equation}\label{eq:direction-far}
		\sum_\nu p_\nu\sum_{j\in\mathcal J}
		\big(K_{\nu,j}[h_\nu]*(f-g_\nu)\big)(x)
		=\sum_{s\ge1}\sum_\nu p_\nu\sum_{j\in\mathcal J}
		\big(K_{\nu,j}[h_\nu]*B_{\nu,j-s}\big)(x).
	\end{equation}
	By \eqref{eq:one-direction-l1} and \eqref{eq:direction-bad},
	\(\|K_{\nu,j}[h]\|_1=\|L_j\|_1\lesssim\|h\|_1\) and
	\(\sum_i\|B_{\nu,i}\|_1\le2\|f\|_1\).
	Since \(\mathcal J\) is finite, the series in \eqref{eq:direction-far}
	converges absolutely in \(L^1(\R^2)\).
	
	For \(s\ge1\), write \(h_\nu=h_{\nu,s}+r_{\nu,s}\), where
	\[
	r_{\nu,s}=h_\nu\one_{\{|h_\nu|>2^{s/32}\}}
	-\frac{\one_{[-2,2]}}4
	\int_{\{|h_\nu|>2^{s/32}\}}h_\nu(t)\,\dd t.
	\]
	Then \(\supp h_{\nu,s}\subset[-2,2]\) and \(\int_\R h_{\nu,s}=0\).
	By \eqref{eq:direction-size}, \(\|h_{\nu,s}\|_1\le\|h_\nu\|_1\lesssim1\) and
	\begin{equation}\label{eq:slope-cut}
		\|h_{\nu,s}\|_\infty
		\le 2^{s/32}+\tfrac14\|h_\nu\|_1\lesssim 2^{s/32}.
	\end{equation}
	Summing in \(s\) and using \eqref{eq:direction-size}, we obtain
	\[
	\sum_{s\ge1}\|r_{\nu,s}\|_1
	\le 2\int_{-2}^2 |h_\nu(t)|
	\sum_{1<2^{s/32}<|h_\nu(t)|}1\,\dd t
	\lesssim\int_{-2}^2\Phi(|h_\nu(t)|)\,\dd t\lesssim1.
	\]
	Hence, by Young's inequality and \eqref{eq:direction-bad},
	\begin{equation}\label{eq:slope-tail}
		\begin{aligned}
			\sum_{s\ge1}\sum_\nu p_\nu\sum_{j\in\mathcal J}
			\|K_{\nu,j}[r_{\nu,s}]*B_{\nu,j-s}\|_1
			&\lesssim\sum_\nu p_\nu\sum_{s\ge1}\|r_{\nu,s}\|_1
			\sum_{j\in\mathcal J}\|B_{\nu,j-s}\|_1\\
			&\lesssim\|f\|_1\sum_\nu p_\nu\sum_{s\ge1}\|r_{\nu,s}\|_1
			\lesssim D\|f\|_1.
		\end{aligned}
	\end{equation}

\smallskip
\noindent\emph{Step 6. Summation over directions.}
Fix \(s\ge1\). For each \(\nu\), let \(h=h_{\nu,s}\) and
\(A(t)=\int_{-\infty}^t h(w)\dd w=-\int_t^\infty h(w)\dd w\).
Thus \(\supp A\subset[-2,2]\).
Set \(U_j(z)=z_1^{-1}\beta(2^{-j}z_1)A(z_2/z_1)\) for \(z_1>0\)
and \(U_j(z)=0\) otherwise.
Then \(U_j\in W^{1,2}(\R^2)\) and \(\partial_2U_j=L_j\)
as in \eqref{eq:one-direction-kernel}.
For \(z_1>0\), writing \(t=z_2/z_1\) and
\(\gamma(r)=r\beta'(r)-\beta(r)\), we have
\begin{equation}\label{eq:primitive-derivatives}
	\partial_1U_j(z)
	=\frac{\gamma(2^{-j}z_1)A(t)-\beta(2^{-j}z_1)t h(t)}{z_1^2}.
\end{equation}

To apply \eqref{eq:separated-derivatives}, define \(G_\nu\) by
\(G_\nu\circ M_\nu=\sum_{j\in\mathcal J}U_j*(B_{\nu,j-s}\circ M_\nu)\).
Then \(G_\nu\in W^{1,2}(\R^2)\) and, since
\(K_{\nu,j}[h]\circ M_\nu=2^kL_j\) and \(\det M_\nu=2^{-k}\),
\begin{equation}\label{eq:direction-primitive}
	2^{-k}\partial_{e_\nu^\perp}G_\nu
	=\sum_{j\in\mathcal J}K_{\nu,j}[h_{\nu,s}]*B_{\nu,j-s}.
\end{equation}

For fixed \(\nu\), the squares \(P=M_\nu^{-1}Q\) are pairwise disjoint.
Since \(\sum_Q|Q|<\infty\) and \(|Q|=2^{-k}\ell(Q)^2\), only finitely
many occur for \(\ell(Q)=2^{j-s}\), \(j\in\mathcal J\).
By Step~3, \(\int_P b_{\nu,Q}(M_\nu z)\dd z=0\) and
\(\|b_{\nu,Q}\circ M_\nu\|_1=2^k\|b_{\nu,Q}\|_1\le8\mu_\nu|P|\).
We apply Lemma~\ref{lem:one-direction} to \(\partial_2U_j\)
and the two terms in \eqref{eq:primitive-derivatives}.
Since \(\|A\|_\infty+\|th\|_\infty\lesssim\|h\|_\infty\),
\eqref{eq:fixed-square}, \eqref{eq:direction-bad} and
\eqref{eq:slope-cut} give
\begin{equation}\label{eq:direction-energy}
	\begin{aligned}
		\|\partial_{e_\nu}G_\nu\|_2^2
		+2^{-2k}\|\partial_{e_\nu^\perp}G_\nu\|_2^2
		&=2^{-k}\|\nabla(G_\nu\circ M_\nu)\|_2^2\\
		&\lesssim (1+s)2^{-s}\mu_\nu\|h\|_\infty^2
		\sum_Q\|b_{\nu,Q}\|_1\\
		&\lesssim (1+s)2^{-15s/16}\mu_\nu\|f\|_1.
	\end{aligned}
\end{equation}
Applying \eqref{eq:separated-derivatives} to \(p_\nu G_\nu\) with
\(d=2^{-k}\), we obtain from \eqref{eq:direction-energy}
\begin{equation}\label{eq:inside-total}
	\left\|2^{-k}\sum_\nu p_\nu\partial_{e_\nu^\perp}G_\nu\right\|_2^2
	\lesssim (1+s)2^{-15s/16}\|f\|_1\sum_\nu p_\nu^2\mu_\nu
	=(1+s)2^{-15s/16}\lambda D\|f\|_1.
\end{equation}
By \eqref{eq:direction-primitive} and \eqref{eq:inside-total},
\begin{equation}\label{eq:direction-bounded-part}
	\sum_{s\ge1}\left\|\sum_\nu p_\nu\sum_{j\in\mathcal J}
	K_{\nu,j}[h_{\nu,s}]*B_{\nu,j-s}\right\|_2
	\lesssim(\lambda D\|f\|_1)^{1/2}.
\end{equation}

By \eqref{eq:direction-good}, \eqref{eq:direction-far},
\eqref{eq:slope-tail} and \eqref{eq:direction-bounded-part},
Chebyshev's inequality on \(E^c\) and the bound
\(|E|\lesssim D\|f\|_1/\lambda\) give \eqref{eq:finite-layers}.
This proves \eqref{eq:same-scale} for \(f\in C_c^\infty(\R^2)\).

Let \(f\in L^1(\R^2)\). Since \(\Omega\in(L\log L)_0(S^1)\),
\eqref{eq:lai-luxemburg} and density allow us to choose
\(f_m\in C_c^\infty(\R^2)\) with \(f_m\to f\) in \(L^1\) and
\(T_\Omega^*(f_m-f)\to0\) a.e.
Thus \(T_\Omega f\) exists and equals \(\lim_m T_\Omega f_m\)
a.e. Fatou's lemma gives \eqref{eq:same-scale}.
\end{proof}

If \(K^{-1}r\le |I_i|\le Kr\) for all \(i\), where \(r>0\)
and \(K\ge1\), the indices \(k_i\) take at most \(C_K\)
distinct values. Hence \eqref{eq:same-scale} still holds
with a constant depending only on \(K\), by the quasi-triangle
inequality in \(L^{1,\infty}(\R^2)\).

\subsection{Proof of Theorem~\ref{thm:scale}}\label{sec:proof-scale}

Let \(\Omega=\sum_\nu c_\nu a_\nu\) be a decomposition in
\(\mathcal A_{\rm sc}^{\Phi}\). For \(k\ge0\), set
\(\Omega_k=\sum_{\nu:k_\nu=k}c_\nu a_\nu\) and
\begin{equation}\label{eq:group-coefficients}
	A_k=\sum_{\nu:k_\nu=k}|c_\nu|.
\end{equation}
Let \(f\in C_c^\infty(\R^2)\) with \(\supp f\subset B(0,R)\).
By cancellation and \(\sum_\nu |c_\nu|\|a_\nu\|_1<\infty\),
\[
T_\Omega f(x)
=\int_{S^1}\Omega(\theta)\int_0^{R+|x|}
\frac{f(x-r\theta)-f(x)}{r}\dd r\dd\sigma(\theta)
=\sum_k T_{\Omega_k}f(x).
\]
Applying Proposition~\ref{equal} to the partial sums defining
\(\Omega_k\), we obtain
\(\|T_{\Omega_k}f\|_{\WL}\lesssim A_k\|f\|_1\).
Hence \eqref{eq:weak-summation} gives
\begin{equation}\label{eq:scale-summation}
	\|T_\Omega f\|_{\WL}
	\le\left\|\sum_k |T_{\Omega_k}f|\right\|_{\WL}
	\lesssim\logsum((A_k)_k)\|f\|_1.
\end{equation}
Taking the infimum in \eqref{eq:scale-summation} over all decompositions
and choices of supporting arcs gives the desired estimate.
The extension to \(L^1(\R^2)\) follows by density.\qed

We also have
\begin{equation}\label{eq:scale-Hardy}
	\mathcal A_{\rm sc}\hookrightarrow\mathcal A_{\rm sc}^{\Phi}
	\hookrightarrow H^1_0(S^1).
\end{equation}
For every \(H^1(S^1)\) atom \(a\) supported in \(I\),
\[
\int_I\frac{|a|}{2}\log\left(e+\frac{|I|\,|a|}{2}\right)\dd\sigma
\le\frac12\log(e+1/2)<1.
\]
This gives the first embedding in \eqref{eq:scale-Hardy}.

For the second, let \(a\) be an atom of \(\mathcal A_{\rm sc}^{\Phi}\)
supported in \(I\). For \(m\ge0\), set \(\lambda_m=2^m/|I|\)
and let \(\{J\}\) be the maximal dyadic subarcs of \(I\) satisfying
\(\int_J|a|\dd\sigma>\lambda_m|J|\).
Set
\[
g_m=a\one_{I\setminus\bigcup_J J}
+\sum_J\left(\frac1{|J|}\int_J a\dd\sigma\right)\one_J.
\]
Then \(\|g_m\|_\infty\le2\lambda_m\),
\(\int_I g_m\dd\sigma=0\) and
\(a=g_0+\sum_{m\ge0}(g_{m+1}-g_m)\) in \(L^1(S^1)\).
Since
\(\int_J(g_{m+1}-g_m)\dd\sigma=0\),
\(\|g_{m+1}-g_m\|_\infty\le6\lambda_m\), we obtain
\begin{align*}
	\|a\|_{H^1(S^1)}
	&\lesssim 1+\sum_{m\ge0}\lambda_m\sum_J|J|\\
	&\lesssim 1+\sum_{m\ge0}
	\int_{\{|a|>\lambda_m/2\}}|a|\dd\sigma\\
	&\lesssim 1+\int_I |a|\log(e+|I|\,|a|)\dd\sigma
	\lesssim1.
\end{align*}
This proves \eqref{eq:scale-Hardy} since
\(\sum_\nu|c_\nu|=\sum_k A_k\le\logsum((A_k)_k)\).

\section{Fourier conditions}\label{sec:frequencies}

To decompose \(\Delta_j\Omega\) into atoms supported on arcs
of length \(2^{-j}\), we shall write \(\Delta_j\Omega\) as a
convolution with a mean-zero kernel supported on a shorter arc.
We construct such kernels by periodizing dilates of compactly
supported functions on \(\R\), so that their multipliers on
\(S^1\) can be computed directly from the Fourier transforms
on \(\R\). For \(q\in\mathcal S(\R)\), write
\(\widehat q(\xi)=\int_\R q(t)e^{-it\xi}\dd t\) and
\(\mathcal P_jq(t)=\sum_{n\in\mathbb Z}2^jq(2^j(t+2\pi n))\), \(j\ge0\).
Then \(2\pi\widehat{\mathcal P_jq}(m)=\widehat q(2^{-j}m)\).
With convolution on \(S^1\) taken with respect to \(\dd t\),
\[
(\mathcal P_jq*h)(x)=\int_\R q(t)h(x-2^{-j}t)\dd t,
\quad
\widehat{\mathcal P_jq*h}(m)=\widehat q(2^{-j}m)\widehat h(m).
\]
Choose an even nonnegative \(\varphi\in C_c^\infty(-1/8,1/8)\) with
\(\int_\R\varphi=1\) and set \(\rho=\varphi*\varphi\),
\(L_j=\mathcal P_j\rho\) and \(P_jh=L_j*h\). Then
\(\supp\rho\subset[-1/4,1/4]\), \(\widehat\rho=|\widehat\varphi|^2\)
and \(\inf_{|\xi|\le3}\widehat\rho(\xi)>0\).
Thus \(2^{-j}L_j'=\mathcal P_j(\rho')\) has mean zero,
is supported on an arc of length \(2^{-j-1}\) and satisfies
\[
2\pi|\widehat{2^{-j}L_j'}(m)|
=2^{-j}|m|\widehat\rho(2^{-j}m)\gtrsim1
\quad\text{for }2^{j-1}\le|m|\le2^{j+1}.
\] Fix \(\psi\in C_c^\infty(\{1/4<|\xi|<3\})\) equal to one on
\(1/2\le|\xi|\le2\). If \(\widehat h(0)=0\), then
\(\psi(2^{-j}m)\widehat{\Delta_jh}(m)=\widehat{\Delta_jh}(m)\) for all \(j\ge0\).

\begin{proposition}\label{prop:frequency-summation}
	Every \(\Omega\in\mathcal E_0\) admits a decomposition into \(H^1(S^1)\)
	atoms for which the sums \(A_j\) in \eqref{eq:group-coefficients} satisfy
	\begin{equation}\label{eq:frequency-logsum}
		A_j\lesssim\|\Delta_j\Omega\|_1\ (j\ge0),
		\quad \logsum((A_j)_j)\lesssim\|\Omega\|_{\mathcal E}.
	\end{equation}
\end{proposition}

\begin{proof}
	Let \(\widehat q(\xi)=\psi(\xi)/(i\xi\widehat\rho(\xi))\) on \(\supp\psi\)
	and zero elsewhere. Then \(q\in\mathcal S(\R)\) and
	\(u_j=(\mathcal P_jq)*\Delta_j\Omega\) satisfies
	\(\|u_j\|_1\le\|q\|_{L^1(\R)}\|\Delta_j\Omega\|_1\).
	Since \(i\xi\widehat\rho(\xi)\widehat q(\xi)=\psi(\xi)\),
	\(\Delta_j\Omega=2^{-j}L_j'*u_j\).
	
	Partition \(S^1\) into arcs \(Q\) of length at most \(2^{-j-1}\).
	Each \(b_Q=2^{-j}L_j'*(u_j\one_Q)\) has mean zero and is supported
	in an arc \(I_Q\) of length \(2^{-j}\). For \(b_Q\ne0\),
	\(b_Q/(2^{-j}\|b_Q\|_\infty)\) is an \(H^1(S^1)\) atom on \(I_Q\). Hence
	\[
	A_j=\sum_Q2^{-j}\|b_Q\|_\infty
	\le 2^{-2j}\|L_j'\|_\infty\|u_j\|_1\lesssim\|\Delta_j\Omega\|_1.
	\]
	Since \(\sum_j\|\Delta_j\Omega\|_1<\infty\), the series
	\(\Omega=\sum_j\Delta_j\Omega=\sum_j\sum_Q b_Q\) converges absolutely
	in \(L^1(S^1)\). Lemma~\ref{lem:logsum} gives \eqref{eq:frequency-logsum}.
\end{proof}

\begin{lemma}\label{logatomic}
	Each \(h\in(F_{\log})_0\) has an \(H^1(S^1)\) atomic decomposition
	\(h=\sum_\nu c_\nu a_\nu\) with
	\begin{equation}\label{weightedatoms}
		\sum_\nu |c_\nu|\log(e+k_\nu)\lesssim\|h\|_{F_{\log}}.
	\end{equation}
\end{lemma}

\begin{proof}
	Set \(d_\ell=1/\log(e+\ell)-1/\log(e+\ell+1)\) and
	\(S=\sum_{\ell\ge0}d_\ell P_\ell\). Then
	\(\|S\|_{L^1\to L^1}\le\sum_\ell d_\ell=1\) and
	\(\widehat{Sg}(m)=s(m)\widehat g(m)\), where
	\(s(\xi)=\sum_{\ell\ge0}d_\ell\widehat\rho(2^{-\ell}\xi)\).
	For \(2^{j-2}\le|\xi|\le3\cdot2^j\), we have
	\(s(\xi)\gtrsim\sum_{\ell\ge j}d_\ell=1/\log(e+j)\).
	For \(0\le r\le6\), the rapid decay of \(\widehat\rho^{(r)}\) gives
	\begin{equation}\label{eq:smoothed-symbol}
		2^{jr}|s^{(r)}(\xi)|\lesssim_r
		\sum_{\ell\ge j}d_\ell+\sum_{\ell<j}2^{-2(j-\ell)}d_\ell
		\lesssim_r\frac1{\log(e+j)},
	\end{equation}
	since \(\log(e+j)\le(1+j-\ell)\log(e+\ell)\) for \(\ell<j\).
	
	Define \(g\in\mathcal D'(S^1)\) by \(\widehat g(m)=\widehat h(m)/s(m)\) and set
	\(\widehat q_j(\xi)=\psi(\xi)/s(2^j\xi)\).
	Then \(\widehat g(0)=0\) and \(\Delta_jg=(\mathcal P_jq_j)*\Delta_jh\).
	By \eqref{eq:smoothed-symbol},
	\(\|(\widehat q_j)^{(r)}\|_\infty\lesssim_r\log(e+j)\) for \(0\le r\le6\).
	Integration by parts gives
	\(|q_j(t)|\lesssim\log(e+j)(1+|t|)^{-6}\).
	By Peetre's maximal inequality,
	\[
	|\Delta_jg(x)|\lesssim\log(e+j)\sup_{t\in\R}
	\frac{|\Delta_jh(x-2^{-j}t)|}{(1+|t|)^3}
	\lesssim\log(e+j)[M(|\Delta_jh|^{1/2})(x)]^2,
	\]
	where \(M\) is the Hardy--Littlewood maximal operator on \(S^1\).
	By the \(H^1\) square function characterization and the Fefferman--Stein inequality \cite{FS},
	\begin{equation}\label{eq:fourier-Hardy}
		\|g\|_{H^1}\lesssim
		\left\|\left(\sum_j\log^2(e+j)[M(|\Delta_jh|^{1/2})]^4
		\right)^{1/4}\right\|_2^2
		\lesssim\|h\|_{F_{\log}}.
	\end{equation}
	
	Let \(a\) be an \(H^1(S^1)\) atom supported in an arc \(I\) centered at \(t_I\).
	Choose \(k\) as in Section~\ref{sec:intro-scales}, so that \(|I|\asymp2^{-k}\).
	Then \(P_\ell a\) has mean zero and is supported in the concentric arc
	\(I_\ell\) of length \(\min\{2\pi,|I|+2^{-\ell}\}\).
	Since \(P_\ell a(x)=\int_I[L_\ell(x-t)-L_\ell(x-t_I)]a(t)\dd t\)
	and \(\|L_\ell\|_1=1\),
	\[
	\|P_\ell a\|_\infty\le
	\min\{\|a\|_\infty,|I|\|L_\ell'\|_\infty\}
	\lesssim\min\{2^k,2^{2\ell-k}\}.
	\]
	Thus \(P_\ell a=C\min\{1,2^{\ell-k}\}a_\ell\), where \(a_\ell\) is an atom
	on \(I_\ell\). Since \(|I_\ell|\ge\max\{|I|,2^{-\ell}\}\), the sum on the
	left of \eqref{weightedatoms} for \(Sa\) is bounded by
	\[
	C\Bigl(\log(e+k)\sum_{\ell\ge k}d_\ell
	+\sum_{\ell<k}2^{\ell-k}\log(e+\ell)d_\ell\Bigr)
	\le C\Bigl(1+\sum_{\ell<k}2^{\ell-k}\Bigr)\lesssim1.
	\]
	Applying \(S\) to an atomic decomposition of \(g\) and using \(Sg=h\)
	and \eqref{eq:fourier-Hardy} gives \eqref{weightedatoms}.
\end{proof}

\begin{proof}[Proof of Corollary~\ref{mainweak}]
	By \eqref{eq:frequency-logsum}, \(\mathcal E_0\hookrightarrow\mathcal A_{\rm sc}\).
	For \(h\in(F_{\log})_0\), \eqref{eq:log-sum-weight} and \eqref{weightedatoms} give
	\[
	\|h\|_{\mathcal A_{\rm sc}}\le\logsum((A_k)_k)
	\lesssim\sum_k A_k\log(e+k)
	=\sum_\nu|c_\nu|\log(e+k_\nu)\lesssim\|h\|_{F_{\log}}.
	\]
	This proves \eqref{eq:fourier-inclusions} by \eqref{eq:log-group} and \eqref{eq:log-join}.
	For \(\Omega=g+h\) as in \eqref{eq:fourier-bound}, set \(c=\widehat g(0)=-\widehat h(0)\).
	Taking \(I=S^1\) for \(g-c\), we obtain by \eqref{eq:fourier-inclusions},
	\eqref{eq:scale-Hardy} and \(2\pi|c|\le\min\{\|g\|_1,\|\Delta_0h\|_1\}\)
	\[
	\|\Omega\|_{\mathcal A_{\rm sc}^{\Phi}}\lesssim
	\|g-c\|_{L\log L}+\|h+c\|_Y\lesssim\|g\|_{L\log L}+\|h\|_Y.
	\]
	Theorem~\ref{thm:scale} gives \eqref{eq:fourier-bound}.
\end{proof}

\begin{remark}\label{spaces}
	Let \(F_{1,2}^{0,b}\) denote the space defined by the square function in
	\eqref{eq:fourier-definitions} with \((1+j)^b\) in place of \(\log(e+j)\).
	For \(b\in\R\), we have
	\begin{equation}\label{sharp-F}
		F_{1,2}^{0,b}(S^1)\hookrightarrow L\log L(S^1)
		\Longleftrightarrow b\ge1.
	\end{equation}
	The same holds on the mean-zero subspaces. For \(b\ge1\), decompose
	\(h-\widehat h(0)=\sum_\nu c_\nu a_\nu\) as in Lemma~\ref{logatomic}
	with \(1+j\) in place of \(\log(e+j)\). Since
	\(\|a_\nu\|_{L\log L}\lesssim1+k_\nu\),
	\[
	\|h\|_{L\log L}\lesssim\|\Delta_0h\|_1+\sum_\nu|c_\nu|(1+k_\nu)
	\lesssim\|h\|_{F_{1,2}^{0,1}}\le\|h\|_{F_{1,2}^{0,b}}.
	\]
	For \(b<1\), let \(v\) be as in Proposition~\ref{prop:scale-example}.
	Then \(v\notin L\log L(S^1)\) by \eqref{eq:scale-example} and
	\((L\log L)_0\subset\mathcal C\). By \eqref{eq:ato-band} and
	\(k_j=\lceil3\log_2 j\rceil\),
	\[
	\|v\|_{F_{1,2}^{0,b}}\le\sum_{\ell\ge0}(1+\ell)^b\|\Delta_\ell v\|_1
	\lesssim_b\sum_{j\ge3}\frac{(1+k_j)^b}{j\log^2j}
	\lesssim_b\sum_{j\ge3}\frac1{j\log^{2-b}j}<\infty.
	\]
\end{remark}

\section{Examples and comparisons of kernel classes}\label{sec:comparisons}

\subsection{Examples for the maximal truncation}\label{sec:ex-maximal}

We obtain two kernels from the same nonnegative function. For an arc
\(I\), write \(u_I=|I|^{-1}\one_I\).

\begin{proposition}\label{prop:tw-kernels}
There is a real odd kernel \(\Omega_{\rm o}\in
B_\infty^{\mathrm{TW}}(S^1)\setminus H^1(S^1)\) for which \(T_{\Omega_{\rm o}}^*\)
is of weak type \((1,1)\). There is also a real kernel
\(\Omega_0\in (B_\infty^{\mathrm{TW}})_0(S^1)\) for which \(T_{\Omega_0}\)
is unbounded from \(L^1(\R^2)\) to \(L^{1,\infty}(\R^2)\).
\end{proposition}
\begin{proof}
Let \(r_j=e^{-2^j}\) and \(D_j=\{\omega(t):0<t<r_j\}\) for \(j\ge1\).
With \(u=\sum_{j\ge1}2^{-j}u_{D_j}\), set
\begin{equation}\label{eq:tw-pair}
 \Omega_{\rm o}(\theta)=u(\theta)-u(-\theta),\quad
 \Omega_0=u-(2\pi)^{-1}.
\end{equation}
Since \(\int_{S^1}u\,\dd\sigma=1\), both kernels have mean zero.
Their block coefficients have finite logarithmic sums.

Let \(H\) be the periodic Hilbert transform. For \(0<t<1/4\),
\[
|H\Omega_{\rm o}(\omega(-t))|
=\frac{1}{\pi}\int_0^{r_1}\frac{u(\omega(s))}{\sin(t+s)}\,\dd s
\gtrsim \sum_{j\ge1}\frac{2^{-j}}{r_j}\int_0^{r_j}\frac{\dd s}{t+s}.
\]
Integrating in \(t\) gives
\[
\int_0^{1/4}|H\Omega_{\rm o}(\omega(-t))|\,\dd t
\gtrsim \sum_{j\ge1}2^{-j}\log\!\left(1+\frac{1}{4r_j}\right)=\infty.
\]
Thus \(\Omega_{\rm o}\notin H^1(S^1)\), and \eqref{eq:odd-maximal}
gives the weak \((1,1)\) estimate for \(T_{\Omega_{\rm o}}^*\).

For \(\Omega_0\), choose \(0\le\eta\le1\) in \(C_c^\infty((-1,1))\)
with \(\eta=1\) on \([-3/4,3/4]\). Let \(R_N=1/r_N\) and set
\(f_N(x)=\eta(x_1/R_N)\eta(x_2)\) and
\(E_N=[-R_N/2,R_N/2]\times[-1/2,1/2]\).
For \(x\in E_N\), \(f_N(x-r\theta)=1\) for \(0<r<1/4\). By
cancellation,
\[
T_{\Omega_0}f_N(x)=\int_{S^1}\Omega_0(\theta)\int_{1/4}^{\infty}
f_N(x-r\theta)\,\frac{\dd r}{r}\,\dd\sigma(\theta).
\]
For \(j\le N\) and \(\theta\in D_j\), the function \(f_N(x-r\theta)\)
equals \(1\) for \(1/4\le r\le (4r_j)^{-1}\), since
\(r\le R_N/4\) and \(r|\theta_2|\le1/4\). If \(f_N(x-r\theta)\ne0\),
then \(r|\theta_2|\le3/2\). Hence for \(x\in E_N\),
\[
T_{\Omega_0}f_N(x)
\ge \sum_{j=1}^N2^{-j}\log(1/r_j)
-\frac{1}{2\pi}\int_0^{2\pi}\log\frac{6}{|\sin t|}\,\dd t
\ge N-C.
\]
Since \(\|f_N\|_1\le4R_N=4|E_N|\), this rules out weak \((1,1)\) bounds
for both \(T_{\Omega_0}\) and \(T_{\Omega_0}^*\).
\end{proof}

We next construct an even kernel to which Theorem~\ref{maxmain}
applies. It lies outside the sum in \eqref{eq:maximal-sum-space} even
if we replace \(\mathcal A\) by \(\mathcal A_{\rm sc}\).

Let \(d(\theta)\) be the arc distance from \(\theta\) to
\(\{e_1,-e_1\}\). Set \(\varphi_j(\theta)=(1-2^jd(\theta))_+\) for \(j\ge0\).

\begin{lemma}\label{lem:tw-atomic-tests}
For \(h\in\mathcal A_{\rm sc}\),
\begin{equation}\label{eq:sc-test}
 \logsum\big((|\langle h,\varphi_j\rangle|)_{j\ge0}\big)
 \lesssim \|h\|_{\mathcal A_{\rm sc}} .
\end{equation}
\end{lemma}

\begin{proof}
For an \(H^1(S^1)\) atom \(a\) on an arc \(I\) of index \(k\),
the size bound and cancellation give
\[
 |\langle a,\varphi_j\rangle|
 \le \min\big\{|I|^{-1}\|\varphi_j\|_1,\,2^j|I|\big\}
 \lesssim 2^{-|j-k|}.
\]
For \(h=\sum_\nu c_\nu a_\nu\), define \(A_k\) by
\eqref{eq:group-coefficients}. Then
\(|\langle h,\varphi_j\rangle|\lesssim\sum_k2^{-|j-k|}A_k\).
By Lemma~\ref{lem:logsum},
\[
 \logsum\big((|\langle h,\varphi_j\rangle|)_j\big)
 \lesssim\logsum\big((2^{-|j-k|}A_k)_{j,k}\big)
 \lesssim\logsum((A_k)_k).
\]
Here we used \(\sum_{\ell\in\mathbb Z}(1+|\ell|)2^{-|\ell|}<\infty\).
Taking the infimum gives \eqref{eq:sc-test}.
\end{proof}

\begin{proposition}\label{prop:tw-atomic-comparison}
There is a real even kernel \(\Omega_{\rm e}\) such that
\begin{equation}\label{eq:even-kernel}
\begin{aligned}
 \Omega_{\rm e}&\in H^1_0(S^1)\cap B_\infty^{\rm TW}(S^1)
              \cap\mathcal C\cap\mathcal A_{\rm sc}^{\Phi},\\
 \Omega_{\rm e}&\notin L\log L+\mathcal A_{\rm sc}+B_{\rm odd}.
\end{aligned}
\end{equation}
The operator \(T_{\Omega_{\rm e}}^*\) is of weak type \((1,1)\).
The kernel fails the Grafakos--Stefanov condition
\cite[(17)]{GrafakosStefanovSurvey} for every \(\alpha>0\).
\end{proposition}

\begin{proof}
For \(s\ge1\), put \(q_s(\omega(t))=2^{s-1}\one_{\{|t|<2^{-s}\}}\)
for \(|t|\le\pi\). Let \(M_n=8^n\), \(L_n=2^n\) and \(d_n=2^{-n}/n^2\).
Set \(Q_n=q_{M_n+L_n}-q_{M_n}\) and
\[
 \Omega_{\rm e}(\theta)=\sum_{n\ge2}d_n\big(Q_n(\theta)+Q_n(-\theta)\big).
\]
Each \(q_s\) is a block and \(\logsum((d_n)_n)<\infty\), so
\(\Omega_{\rm e}\in B_\infty^{\rm TW}\) by \eqref{eq:log-join}.
On the supporting arc \(I\) of \(q_{M_n}\) we have
\(\int_I Q_n\,\dd\sigma=0\), \(\|Q_n\|_1\le2\) and
\(|I|\|Q_n\|_\infty\le 2^{L_n}\). For \(C\) sufficiently large,
\[
 \int_I\frac{|Q_n|}{CL_n}\log\left(e+\frac{|I|\,|Q_n|}{CL_n}\right)\dd\sigma
 \le \frac{2}{CL_n}\log\left(e+\frac{2^{L_n}}{CL_n}\right)\le1.
\]
Thus \(Q_n/(CL_n)\) is an atom for both \(\mathcal A_{\rm sc}^{\Phi}\)
and \(\mathcal C\). Since \(d_nL_n=n^{-2}\), the first line of
\eqref{eq:even-kernel} follows from \eqref{eq:log-group},
\eqref{eq:log-join} and \eqref{eq:scale-Hardy}.

To prove the second line of \eqref{eq:even-kernel}, note that
\begin{equation}\label{eq:tent-mean}
 \langle q_s,\varphi_j\rangle=
 \begin{cases}
  1-2^{j-s-1},& s\ge j,\\
  2^{s-j-1},&s<j.
 \end{cases}
\end{equation}
This increases with \(s\). Since \(\varphi_j\) is even, for \(M_n<j<M_n+L_n\)
we have
\begin{equation}\label{eq:even-lower}
 \langle\Omega_{\rm e},\varphi_j\rangle\ge 2d_n(3/4-1/4)=d_n.
\end{equation}
Suppose \(\Omega_{\rm e}=g+h+o\), with \(g\in L\log L\),
\(h\in\mathcal A_{\rm sc}\) and \(o\in B_{\rm odd}\).
Then \(\langle o,\varphi_j\rangle=0\). For \(M_n<j<M_n+L_n\),
splitting at \(|g|=2^{j/2}\) gives
\[
 |\langle g,\varphi_j\rangle|
 \lesssim 2^{-j/2}+\frac1j\int_{S^1}|g|\log(e+|g|)\,\dd\sigma
 \lesssim_g 8^{-n}=o(d_n).
\]
Hence \(|\langle h,\varphi_j\rangle|\ge d_n/2\) on these disjoint
ranges for all large \(n\). This contradicts \eqref{eq:sc-test}, since
\[
 \sum_{n\ge2}(L_n-1)d_n\log(1/d_n)\gtrsim\sum_{n\ge2}n^{-1}=\infty .
\]

The weak \((1,1)\) estimate for \(T_{\Omega_{\rm e}}^*\) follows
from \eqref{eq:paired-maximal}.

On \(\supp\varphi_j\) we have \(|\theta_2|\le2^{-j}\).
Taking \(j=M_n+1\) in \eqref{eq:even-lower} gives, for every \(\alpha>0\),
\[
 \int_{S^1}|\Omega_{\rm e}(\theta)|
 \left(\log\frac1{|\theta_2|}\right)^{1+\alpha}\dd\sigma(\theta)
 \gtrsim_\alpha d_nM_n^{1+\alpha}\longrightarrow\infty .\qedhere
\]
\end{proof}

\subsection{Summation according to arc length}\label{sec:ex-scales}

By Proposition~\ref{prop:tw-kernels} and \eqref{eq:scale-Hardy},
\(\Omega_{\rm o}\in\mathcal C\setminus\mathcal A_{\rm sc}^{\Phi}\).
We now give a kernel in \(\mathcal A_{\rm sc}\setminus\mathcal C\).

\begin{proposition}\label{prop:scale-example}
There is a real even kernel \(v\) such that
\begin{equation}\label{eq:scale-example}
 v\in\mathcal A_{\rm sc}\setminus\mathcal C,\quad
 v\in\mathcal E_0\cap(F_{\log})_0.
\end{equation}
In particular, \(\mathcal C\) and \(\mathcal A_{\rm sc}^{\Phi}\)
are incomparable.
\end{proposition}

\begin{proof}
We first give a necessary condition for membership in \(\mathcal C\).
For \(j\ge3\), let \(U_j=\{\omega(t):1/(j+1)<t<1/j\}\).
Choose \(J_j\subset U_j\) of length \(2^{-k_j}\), where
\(k_j=\lceil3\log_2 j\rceil\). For every arc \(I\),
\begin{equation}\label{eq:arc-packing}
 \sum_{j\ge3}|I\cap J_j|^{1/2}\lesssim |I|^{1/2}.
\end{equation}
Indeed, at most two \(U_j\) meet \(I\) without being contained in it,
up to endpoints. For the remaining terms in \eqref{eq:arc-packing},
\[
 \sum_{U_j\subset I}|J_j|^{1/2}
 \lesssim\sum_{U_j\subset I}\int_{1/(j+1)}^{1/j}t^{-1/2}\,\dd t
 \le\int_0^{|I|}t^{-1/2}\,\dd t=2|I|^{1/2}.
\]

We claim that every \(h\in\mathcal C\) satisfies
\begin{equation}\label{eq:C-test}
 \logsum\left(\left(\int_{J_j}|h|\,\dd\sigma\right)_{j\ge3}\right)
 \lesssim\|h\|_{\mathcal C}.
\end{equation}
Let \(a\) be a \(\mathcal C\) atom on \(I\cup(-I)\).
Set \(p_j=\int_{J_j}|a|\,\dd\sigma\) and
\(\tau_j=|J_j\cap(I\cup(-I))|/|I|\).
By \eqref{eq:arc-packing}, \(\sum_j\sqrt{\tau_j}\lesssim1\).
For \(p_j>0\), use \(1+\log t\le t\) and Jensen's inequality
on \(J_j\cap(I\cup(-I))\) to obtain
\[
\begin{aligned}
 p_j\log(e/p_j)
 &=p_j\big(1+2\log(\sqrt{\tau_j}/p_j)\big)+p_j\log(p_j/\tau_j)\\
 &\le 2\sqrt{\tau_j}+p_j\log(e+p_j/\tau_j)\\
 &\le 2\sqrt{\tau_j}+\int_{J_j}|a|\log(e+|I|\,|a|)\,\dd\sigma .
\end{aligned}
\]
Thus \(\sum_{j:p_j>0}p_j\log(e/p_j)\lesssim1\) by \eqref{eq:paired-local}.

For a \(\mathcal C\) decomposition \(h=\sum_\nu c_\nu a_\nu\), set
\(p_{\nu j}=\int_{J_j}|a_\nu|\,\dd\sigma\) and \(D=\sum_\nu|c_\nu|\).
Since \(\sum_jp_{\nu j}\le1\), monotonicity and \eqref{eq:log-group} give
\[
 \logsum\left(\left(\int_{J_j}|h|\,\dd\sigma\right)_j\right)
 \le\sum_{\nu,j:\,|c_\nu|p_{\nu j}>0}
 |c_\nu|p_{\nu j}\log\frac{eD}{|c_\nu|p_{\nu j}}
 \lesssim\logsum((|c_\nu|)_\nu).
\]
Taking the infimum proves \eqref{eq:C-test}.

To prove \eqref{eq:scale-example}, denote the two halves of \(I\)
by \(I^+\) and \(I^-\). Set
\begin{equation}\label{eq:test-atom}
 a_I=|I|^{-1}(\one_{I^+}-\one_{I^-}).
\end{equation}
For \(|I|=2^{-k}\), we have
\begin{equation}\label{eq:ato-band}
 \|\Delta_\ell a_I\|_1\lesssim 2^{-|\ell-k|}.
\end{equation}
Indeed, the kernel \(K_\ell\) of \(\Delta_\ell\) satisfies
\(\|K_\ell'\|_1\lesssim2^\ell\) and
\(\int_{-\pi}^{\pi}|tK_\ell(t)|\,\dd t\lesssim2^{-\ell}\)
by periodization. For \(\ell\le k\), cancellation gives
\(\|\Delta_\ell a_I\|_1\le |I|\|K_\ell'\|_1\).
For \(\ell>k\), use \(\int K_\ell=0\) and
\(\|a_I(\cdot-t)-a_I\|_1\lesssim 2^k|t|\).

Let \(c_j=(j\log^2j)^{-1}\) and set
\[
 v(\theta)=\sum_{j\ge3}c_j\big(a_{J_j}(\theta)+a_{J_j}(-\theta)\big).
\]
Since \(\int_{J_j}|v|\,\dd\sigma=c_j\) and
\(\sum_j c_j\log(1/c_j)=\infty\), \eqref{eq:C-test} gives
\(v\notin\mathcal C\). For this decomposition, \eqref{eq:log-sum-weight}
and \eqref{eq:ato-band} give
\[
 \logsum((A_k)_k)+\sum_{\ell\ge0}\log(e+\ell)\|\Delta_\ell v\|_1
 \lesssim\sum_{j\ge3}c_j\log(e+k_j)<\infty.
\]
This proves \eqref{eq:scale-example} by \eqref{eq:frequency-weighted}.
\end{proof}

We obtain
\begin{equation}\label{eq:strict-scales}
 \mathcal A\subsetneq\mathcal A_{\rm sc}
 \subsetneq\mathcal A_{\rm sc}^{\Phi}.
\end{equation}
The inclusions in \eqref{eq:strict-scales} follow from
\eqref{eq:log-group} and \eqref{eq:scale-Hardy}.
For strictness, \eqref{eq:scale-example} and \(\mathcal A\subset\mathcal C\)
give \(v\in\mathcal A_{\rm sc}\setminus\mathcal A\), and
\eqref{eq:even-kernel} gives
\(\Omega_{\rm e}\in\mathcal A_{\rm sc}^{\Phi}\setminus
(L\log L+\mathcal A_{\rm sc})\).

\subsection{The two Fourier conditions}\label{sec:ex-fourier}

The kernel \(v\) in Proposition~\ref{prop:scale-example} satisfies
both Fourier conditions in Corollary~\ref{mainweak}. We add two
different lacunary series to \(v\) to separate these conditions.

\begin{proposition}\label{relations}
There are real even kernels \(\Omega_{\mathcal E}\) and \(\Omega_F\)
such that
\begin{equation}\label{eq:fourier-separation}
 \Omega_{\mathcal E}\in\mathcal E_0\setminus(F_{\log}\cup\mathcal C),
 \quad
 \Omega_F\in(F_{\log})_0\setminus(\mathcal E\cup\mathcal C).
\end{equation}
In particular, \(\mathcal E_0\) and \((F_{\log})_0\) are incomparable.
\end{proposition}

\begin{proof}
For a real sequence \(d\in\ell^2\), let
\(S_d(\omega(t))=\sum_{j\ge1}d_j\cos(2^jt)\).
The series converges in \(L^2_0(S^1)\) and \(S_d\) is even.
Since \(\Delta_0S_d=0\) and
\(\Delta_jS_d(\omega(t))=d_j\cos(2^jt)\) for \(j\ge1\), we have
\begin{equation}\label{eq:lacunary-norms}
\begin{aligned}
 \|S_d\|_{\mathcal E}&=4\logsum((|d_j|)_j),\\
 4\|(\log(e+j)d_j)_j\|_{\ell^2}
 &\le \|S_d\|_{F_{\log}}
 \le 2\pi\|(\log(e+j)d_j)_j\|_{\ell^2}.
\end{aligned}
\end{equation}
The lower bound follows from Minkowski's inequality and
\(\int_0^{2\pi}|\cos(2^jt)|\,\dd t=4\).

Take \(d_{2^{m^2}}=m^{-2}\) for \(m\ge2\) and \(d_j=0\) otherwise. Then
\(\logsum((|d_j|)_j)<\infty\), while
\(m^{-2}\log(e+2^{m^2})\ge\log2\).
For \(d'_j=((1+j)\log(e+j))^{-1}\) we have
\((\log(e+j)d'_j)_j\in\ell^2\) and \(\sum_jd'_j=\infty\).
Thus \eqref{eq:lacunary-norms} gives
\(S_d\in\mathcal E_0\setminus F_{\log}\) and
\(S_{d'}\in(F_{\log})_0\setminus\mathcal E\).
Both functions belong to \(L^2_0\subset(L\log L)_0\subset\mathcal C\).
By \eqref{eq:scale-example}, \(v\notin\mathcal C\) and
\(v\in\mathcal E_0\cap(F_{\log})_0\).
Hence \(\Omega_{\mathcal E}=v+S_d\) and \(\Omega_F=v+S_{d'}\)
satisfy \eqref{eq:fourier-separation}.
\end{proof}

Corollary~\ref{mainweak} gives the weak \((1,1)\) estimates for
\(T_{\Omega_{\mathcal E}}\) and \(T_{\Omega_F}\). Neither kernel
satisfies the hypothesis of Theorem~\ref{maxmain}.

\begin{remark}\label{prop:hccomparison}
We compare \(\mathcal C\) with the kernel class of Chen and Ji
\cite{ChenJiHC}. We have
\begin{equation}\label{eq:chen-ji-examples}
 \Omega_0\in\mathcal{HC}_0\setminus\mathcal C,\quad
 \Omega_2\in\mathcal A\setminus(L\log L+\mathcal{HC}).
\end{equation}
Indeed, \eqref{eq:tw-pair} gives
\(|\Omega_0|\le(2\pi)^{-1}+\sum_{j\ge1}2^{-j}u_{D_j}\).
Since \(\sum_j2^{-j/2}<\infty\), \cite[Theorem~1.2]{ChenJiHC} gives
\(\Omega_0\in\mathcal{HC}_0\). Proposition~\ref{prop:tw-kernels}
and Theorem~\ref{maxmain} give \(\Omega_0\notin\mathcal C\).

For the second assertion in \eqref{eq:chen-ji-examples}, take
disjoint arcs \(K_m\) of lengths \(s_m=2^{-m^2}\).
With \(\lambda_m=1/(m\log^3 m)\), set
\begin{equation}\label{explicit}
 \Omega_2=\sum_{m\ge3}\lambda_m a_{K_m}.
\end{equation}
By \eqref{eq:log-sum-weight}, \(\logsum((\lambda_m)_m)<\infty\),
so \(\Omega_2\in\mathcal A\).
Put \(\beta_m=\lambda_m/(2s_m)\). By \eqref{eq:test-atom},
\(|\Omega_2|=2\beta_m\) almost everywhere on \(K_m\).
For \(t,\alpha>0\), since \(\log\beta_m\asymp m^2\) for large \(m\), we have
\[
 \int_{S^1}\Phi_\alpha(t|\Omega_2|)\,\dd\sigma
 \gtrsim_{t,\alpha} \sum_{m\ \mathrm{large}}\lambda_m m^{2\alpha}
 =\infty.
\]
For every \(F\in L\log L\),
\[
 \frac{\sigma(K_m\cap\{|F|\ge\beta_m\})}{s_m}
 \le \frac{\int_{K_m}|F|\log(e+|F|)\,\dd\sigma}
 {s_m\beta_m\log(e+\beta_m)}\longrightarrow0,
\]
since the denominator is comparable to \(\lambda_m m^2\to\infty\).
Thus \(\sigma(\{|\Omega_2-F|>\beta_m\})\gtrsim s_m\).
The intervals \((\beta_m/2,\beta_m)\) are eventually disjoint, so
\[
 \int_0^\infty \bigl(t\,\sigma(\{|\Omega_2-F|>t\})\bigr)^{1/2}\frac{\dd t}{t}
 \gtrsim\sum_{m\ \mathrm{large}}\sqrt{\lambda_m}=\infty.
\]
Since \(\mathcal{HC}\hookrightarrow L^{1,1/2}\)
by \cite[Theorem~1.3]{ChenJiHC}, we have \(\Omega_2-F\notin\mathcal{HC}\).
This proves \eqref{eq:chen-ji-examples}.
\end{remark}

\section{Proof of Theorem~\ref{thm:counterexample}}\label{sec:counterexample}

We shall construct a real even kernel $\Omega\in H^1_0(S^1)$
with $\widehat\Omega(2m)>0$ for all $m\in\mathbb Z\setminus\{0\}$.
For every sufficiently large $j$ and each $\tau=\pm1$, we shall find
a nonnegative $f\in C_c^\infty(\R^2)$ with $\|f\|_1=1$ such that
\begin{equation}\label{eq:ce-large}
	|\{x\in[0,1]^2:\tau T_\Omega f(x)>c2^j\}|\ge c.
\end{equation}

\smallskip
\noindent\emph{Step 1. Construction of the kernel.}
For $0<\rho<1$ and $\theta=(\cos t,\sin t)$, set
\[
\omega_\rho(\theta)=\frac{\rho}{2\pi}
\frac{\rho^2\theta_1^2-\theta_2^2}
{(\rho^2\theta_1^2+\theta_2^2)^2}.
\]
Let $q=(1-\rho)/(1+\rho)$. Then $\omega_\rho$ is even and
$\omega_\rho(\theta)=\Re G_\rho(e^{it})$, where
\[
G_\rho(z)=\frac{(1-q^2)z^2}{2\pi(1-qz^2)^2}
=\frac{1-q^2}{2\pi}\sum_{m\ge1}m q^{m-1}z^{2m}.
\]
Thus $\widehat{\omega_\rho}(0)=0$ and
\[
\widehat{\omega_\rho}(\pm2m)=\frac{1-q^2}{4\pi}m q^{m-1}>0,
\quad m\ge1.
\]
By the conjugate function characterization of $H^1(S^1)$,
\[
\|\omega_\rho\|_{H^1(S^1)}
\lesssim \int_0^{2\pi}|G_\rho(e^{it})|\,\dd t
=\frac1{2\pi}\int_0^{2\pi}
\frac{1-q^2}{|1-qe^{2it}|^2}\,\dd t=1.
\]

Let $E_\rho(y)=(\rho/2\pi)\log|(\rho y_1,y_2)|$. Then
$(\partial_1^2+\rho^2\partial_2^2)E_\rho=\rho^2\delta_0$.
For $f\in C_c^\infty(\R^2)$, integrating by parts over
$|y|>\varepsilon$ and letting $\varepsilon\to0$ gives
\[
(\partial_2^2E_\rho)*f=T_{\omega_\rho}f+c_\rho f,
\quad c_\rho=\frac{\rho}{2\pi}\int_{S^1}
\frac{\theta_2^2}{\rho^2\theta_1^2+\theta_2^2}\,\dd\sigma(\theta)
=\frac{\rho}{1+\rho}.
\]
The convolution on the left is smooth and $O_{\rho,f}(|x|^{-2})$
at infinity, hence belongs to $L^2(\R^2)$. Taking Fourier transforms,
we obtain the multiplier of $T_{\omega_\rho}$,
\begin{equation}\label{eq:ce-multiplier}
	m_\rho(\xi)=\frac{\rho^2\xi_2^2}{\xi_1^2+\rho^2\xi_2^2}-c_\rho,
	\quad \xi\ne0.
\end{equation}

We combine the kernels $\omega_\rho$ at widely separated scales.
For $j\ge1$, let $D_j=16^j$, $R_j=D_j^3$, $H_j=R_j^{D_j}$ and
$B_j=2^{H_j}$. Set $K_{j,0}=\{0\}$ and
\[
K_{j,d}=K_{j,d-1}\cup(10R_j^{d-1}+K_{j,d-1}),
\quad 1\le d\le D_j.
\]
Then $K_{j,d}\subset[0,R_j^d)$ and $\#K_{j,d}=2^d$. Define
\begin{equation}\label{eq:ce-kernel}
	\Omega_j=2^{-D_j}
	\sum_{k\in K_{j,D_j}}\omega_{B_j^{-(2k+1)}},
	\quad
	\Omega=\sum_{j\ge1}2^{-j}\Omega_j.
\end{equation}
Since $\|\Omega_j\|_{H^1(S^1)}\lesssim1$, the series converges
absolutely in $H^1(S^1)$. Thus $\Omega\in H^1_0(S^1)$ is real and even.
All the coefficients in \eqref{eq:ce-kernel} are positive, so
$\widehat\Omega(\pm2m)>0$ for every $m\ge1$.

For $f\in C_c^\infty(\R^2)$, subtracting $f(x)$ from $f(y)$
on $|x-y|<1$ gives $T_\Omega f=\sum_{j\ge1}2^{-j}T_{\Omega_j}f$
by absolute convergence. The multiplier $m$ of $T_\Omega$ is given by
\eqref{eq:ce-kernel} with $\omega_\rho$ replaced by $m_\rho$.
Since $|m_\rho|\le1$, the series converges uniformly on
$\R^2\setminus\{0\}$. Thus $m$ is continuous there and $|m|\le1$.

\smallskip
\noindent\emph{Step 2. A Fourier multiplier on a product of circles.}
Fix $j$ and write $D=D_j$, $R=R_j$, $H=H_j$, $B=B_j$
and $K_d=K_{j,d}$. For $k\in K_D$, $\rho=B^{-(2k+1)}$ and
$t,h\in\mathbb Z$, we have
\[
m_\rho(B^{2h},B^{2t})+c_\rho
=\frac{1}{1+B^{2(2k+1-2(t-h))}}
=\one_{\{t-h>k\}}+O(B^{-2}).
\]
For $0\le d\le D$, set
\[
P_d(s)=2^{-d}\sum_{k\in K_d}\one_{\{s>k\}}-\frac12.
\]
For $1\le d\le D$, put $W=R^{d-1}$.
Since $K_{d-1}\subset[0,W)$ and
$K_d=K_{d-1}\cup(10W+K_{d-1})$, we have
\begin{equation}\label{eq:ce-recursion}
	\begin{aligned}
		P_d(s)&=\frac12 P_{d-1}(s)-\frac14,
		&&0<s<W,\\
		P_d(s)&=0,
		&&W\le s\le10W,\\
		P_d(10W+s)&=\frac12 P_{d-1}(s)+\frac14,
		&&0<s<W.
	\end{aligned}
\end{equation}

On finite products of $\mathbb T=\R/\mathbb Z$ we use normalized
Lebesgue measure and the characters $e^{2\pi i\nu\cdot z}$.
Assign to each coordinate $z_v$ a pair of positive integers $(t_v,h_v)$.
For $\nu\ne0$, put $t_*=\max_{\nu_v\ne0}t_v$ and
$h_*=\max_{\nu_v\ne0}h_v$. Define $C_d$ by $\widehat{C_dF}(0)=0$ and
\begin{equation}\label{eq:ce-discrete}
	\widehat{C_dF}(\nu)
	=P_d(t_*-h_*)\widehat F(\nu),
	\quad \nu\ne0.
\end{equation}
The symbol of $C_d$ is real and even, and $|P_d|\le1/2$.
Thus $C_d$ preserves real-valued functions and
$\|C_d\|_{2\to2}\le1/2$.

Let $a=1/D$, $T=D^2$ and $F_0=1$. For $1\le d\le D$, write
$L=F_{d-1}(z')$, $U=F_{d-1}(z'')$, $\ell=\one_{[0,a)}(x)$ and
$r=\one_{[0,a)}(y)$, where $x,y,z',z''$ are disjoint groups of
coordinates. Set
\begin{equation}\label{eq:ce-product}
	G=(1-\ell)(1-r)+(2D-1)\ell rLU,
	\quad
	F_d=\prod_{i=1}^T G_i,
\end{equation}
where $G_i=G(x_i,y_i,z_i',z_i'')$ and the coordinate
groups are mutually disjoint.
Since $(1-a)^2+(2D-1)a^2=1$, it follows by induction that
$F_d\ge0$ and $\int F_d=1$.

To make the symbol vanish at the frequencies of $G_i$
involving both $(x_i,z_i')$ and $(y_i,z_i'')$, we set
\[
\begin{array}{c|cccc}
	& x_i & z_i' & y_i & z_i''\\[2pt]
	\hline
	t_v-12iW & W & t+W & 3W & t+4W\\[2pt]
	h_v-12iW & 0 & h+W & -6W & h-6W
\end{array},
\]
where $(t,h)$ is the pair assigned to the corresponding
coordinate of $F_{d-1}$.
By induction, $0<h<t<W$. Since $12T+5<R$, we have
$0<h_v<t_v<R^d$.
The $t_v$ are pairwise distinct, as are the $h_v$.
Moreover, both coordinates of each pair in $G_{i+1}$
exceed the corresponding coordinates of every pair in $G_i$.

The common shift $(12iW,12iW)$ does not affect $t_*-h_*$
for any nonzero frequency of $G_i$. We therefore suppress $i$
when considering a single factor.
Set $X_0=0$, $X_d=C_dF_d$, $Y=C_dG$, $Y_i=C_dG_i$ and
$\vartheta=1-a/2$. Writing $X_L=X_{d-1}(z')$ and
$X_U=X_{d-1}(z'')$, we claim that
\begin{align}
	Y&=\vartheta\left\{
	\ell\left(X_L-\frac{L-1}{2}\right)
	+r\left(X_U+\frac{U-1}{2}\right)
	\right\},
	\label{eq:ce-factor}\\
	X_d&=\sum_{i=1}^T
	\left(\prod_{p<i}G_p\right)Y_i.
	\label{eq:ce-telescope}
\end{align}

For $\nu\in\supp\widehat G$ with nonzero components in both
$(x,z')$ and $(y,z'')$, the maximum $t_*$ is attained in
$(y,z'')$ and $h_*$ in $(x,z')$. Hence $W<t_*-h_*<5W$.
If only the $x$-component or only the $y$-component is
nonzero, then $t_*-h_*=W$ or $9W$, respectively.
In both cases the symbol vanishes by \eqref{eq:ce-recursion}.

For the remaining frequencies, we use
\[
\int G\,\dd y\,\dd z''=(1-a)(1-\ell)+(2-a)\ell L,
\quad
\int G\,\dd x\,\dd z'=(1-a)(1-r)+(2-a)rU.
\]
Keeping the nonzero frequencies in $z'$ and $z''$, respectively, gives
\[
C_dG=(2-a)\bigl[C_d\bigl(\ell(L-1)\bigr)+C_d\bigl(r(U-1)\bigr)\bigr].
\]
On the Fourier support of $\ell(L-1)$, both maxima
are attained in $z'$, and the difference $t_*-h_*$
is unchanged from the preceding level.
On the Fourier support of $r(U-1)$, both maxima
are attained in $z''$, and the difference increases by $10W$.
It follows from \eqref{eq:ce-recursion} that
\[
\begin{aligned}
	C_d\bigl(\ell(L-1)\bigr)
	&=\ell\left(\frac12X_L-\frac14(L-1)\right),\\
	C_d\bigl(r(U-1)\bigr)
	&=r\left(\frac12X_U+\frac14(U-1)\right).
\end{aligned}
\]
This proves \eqref{eq:ce-factor}.

Finally, write
\[
F_d-1=\sum_{i=1}^T\left(\prod_{p<i}G_p\right)(G_i-1).
\]
Since $\widehat{G_i-1}(0)=0$, every frequency of the
$i$th summand has a nonzero component in the coordinates
of $G_i$. By the ordering of the pairs $(t_v,h_v)$,
both maxima are attained in these coordinates.
Thus
\[
C_d\left(\left(\prod_{p<i}G_p\right)(G_i-1)\right)
=\left(\prod_{p<i}G_p\right)C_dG_i.
\]
Summing over $i$ gives \eqref{eq:ce-telescope}.

\smallskip
\noindent\emph{Step 3. A lower bound on the zero set of $F_D$.}
We show that for each $\tau=\pm1$,
\begin{equation}\label{eq:ce-zero}
	\left|\left\{F_D=0,\ \tau X_D>\sqrt D/8\right\}\right|
	\ge\frac1{96}.
\end{equation}

Write $\ell_i=\one_{[0,a)}(x_i)$ and $r_i=\one_{[0,a)}(y_i)$.
Let $i$ be the least integer for which $(\ell_i,r_i)\ne(0,0)$,
if any. The set on which this first pair is $(1,0)$ or $(0,1)$
has measure
\[
p=2a(1-a)\sum_{i=1}^T(1-a)^{2(i-1)}
=\frac{2(1-a)}{2-a}\bigl(1-(1-a)^{2T}\bigr)\ge1-a,
\]
since $(1-a)^{2T}\le e^{-2D}\le a/2$. Each case has measure $p/2$.
Set
\[
(z,\epsilon)=
\begin{cases}
	(z_i',1),  &(\ell_i,r_i)=(1,0),\\
	(z_i'',-1),&(\ell_i,r_i)=(0,1).
\end{cases}
\]
In either case, $G_k=1$ and $Y_k=0$ for $k<i$, while $G_i=0$.
Thus $F_d=0$ and $X_d=Y_i$ by \eqref{eq:ce-telescope}.
If $F_{d-1}(z)=0$, then \eqref{eq:ce-factor} gives
\begin{equation}\label{eq:ce-sign}
	X_d=\vartheta\left(X_{d-1}(z)+\frac{\epsilon}{2}\right).
\end{equation}
For $d=1$, \eqref{eq:ce-factor} gives $X_1=0$ since $F_0=1$ and $X_0=0$.

Starting with $F_D$, repeat the selection in the chosen group of
coordinates down to $F_1$. Each selection depends only on the
coordinates $(x_i,y_i)_{i=1}^T$ at that level. The $2^D$ sign sequences
$(\epsilon_1,\ldots,\epsilon_D)$ thus determine pairwise disjoint sets,
each of measure $(p/2)^D$ by Fubini's theorem. On each such set, iterating
\eqref{eq:ce-sign} from $d=D$ down to $d=2$ gives
\[
F_D=0,\quad X_D=S=\frac12\sum_{s=1}^{D-1}\vartheta^s\epsilon_s,
\]
where the signs are numbered in the order of selection.

Let $\Av$ denote the average over all choices of signs.
Since $\vartheta^D\ge1/2$, we have
\[
V=\Av S^2=\frac14\sum_{s=1}^{D-1}\vartheta^{2s}\ge\frac{D}{32},
\quad \Av S^4\le3V^2.
\]
By Cauchy--Schwarz,
\[
\frac V2
\le\Av\bigl(S^2\one_{\{S^2>V/2\}}\bigr)
\le\sqrt3\,V
\bigl(\Av\one_{\{S^2>V/2\}}\bigr)^{1/2}.
\]
Since $\sqrt{V/2}\ge\sqrt D/8$, symmetry gives
$\Av\one_{\{\tau S>\sqrt D/8\}}\ge1/24$. Hence
\[
\left|\left\{F_D=0,\ \tau X_D>\sqrt D/8\right\}\right|
\ge p^D\Av\one_{\{\tau S>\sqrt D/8\}}\ge\frac1{96},
\]
where we used $p^D\ge(1-1/D)^D\ge1/4$.

\smallskip
\noindent\emph{Step 4. Separation of the frequencies.}
Let $F=F_D$ and denote by $N$ the number of its variables.
Let $M=B^{1/4}$ and let $P$ be the convolution of $F$ with
the Fej\'er kernel of order $M$ in each variable. Then $P\ge0$,
$\widehat P(0)=1$, $\supp\widehat P\subset[-M,M]^N$ and
\begin{equation}\label{eq:ce-fejer}
	\|P-F\|_2\lesssim NM^{-1/2}\|F\|_\infty=o(1)
	\quad\text{as }j\to\infty.
\end{equation}
Indeed, with all other variables fixed, $F$ is constant
on each of $[0,a)$ and $[a,1)$. Its Fourier coefficients
of order $l\ne0$ in this variable are therefore bounded by
$\|F\|_\infty/|l|$. By Parseval's identity, the squared
$L^2$ error in one variable is at most
\[
2\|F\|_\infty^2
\left(\frac{M}{(M+1)^2}+\sum_{l>M}\frac1{l^2}\right)
\lesssim M^{-1}\|F\|_\infty^2.
\]
Summing over the variables and using the $L^2$ contractivity
of Fej\'er means gives the first inequality in
\eqref{eq:ce-fejer}.
Since the $t_v$ are distinct, $N<H$. By \eqref{eq:ce-product},
$\log\|F\|_\infty\le(2T)^D\log(2D)=o(H)$. Thus
$N\|F\|_\infty=B^{o(1)}$, proving \eqref{eq:ce-fejer}.

Define $A:\R^2\to\R^N$ by $(Ax)_v=B^{2h_v}x_1+B^{2t_v}x_2$
and set $\xi_\nu=2\pi A^{\mathsf T}\nu$.
For $0<\|\nu\|_\infty\le M$, the distinctness of the
$h_v$ gives
\[
\left|\sum_{h_v<h_*}\nu_v B^{2h_v}\right|
\le\frac{M}{B^2-1}B^{2h_*}.
\]
The same estimate holds for the $t_v$.
Thus both coordinates of $\xi_\nu$ are nonzero and,
writing $s=t_*-h_*$, we have
\[
\frac1{4M}B^{-2s}
\le\left|\frac{\xi_{\nu,1}}{\xi_{\nu,2}}\right|
\le4M B^{-2s}.
\]

Write $Q_\rho(\xi)=m_\rho(\xi)+c_\rho$.
For $\rho=B^{-(2k+1)}$ with $k\in K_D$, we have $s,k\in\mathbb Z$ and hence
\[
\left|\frac{\xi_{\nu,1}}{\rho\xi_{\nu,2}}\right|
\begin{cases}
	\le 4M/B,&s>k,\\
	\ge B/(4M),&s\le k.
\end{cases}
\]
For $\rho=B_i^{-(2k+1)}$ with $k\in K_{i,D_i}$, we have
$H_i\le-\log_2\rho\le2H_i^2$. Since $H_{i+1}>4H_i^2$,
$\rho\ge B^{-1}$ for $i<j$ and $\rho\le B^{-4H}$ for $i>j$.
Using $1\le s<H$ and $M=B^{1/4}$, we obtain
\begin{equation}\label{eq:ce-selection}
	Q_\rho(\xi_\nu)=
	\begin{cases}
		1+O(B^{-3/2}),&i<j,\\
		\one_{\{s>k\}}+O(B^{-3/2}),&i=j,\\
		O(B^{-3/2}),&i>j.
	\end{cases}
\end{equation}

Let $\bar c$ be the sum defining $\Omega$ in \eqref{eq:ce-kernel}
with $c_\rho$ in place of $\omega_\rho$. Set
$\gamma_j=\sum_{i=1}^{j-1}2^{-i}+2^{-j-1}-\bar c$, so $|\gamma_j|\le1$.
By \eqref{eq:ce-multiplier} and \eqref{eq:ce-selection},
\begin{equation}\label{eq:ce-symbol}
	m(\xi_\nu)=2^{-j}P_D(t_*-h_*)+\gamma_j+O(B^{-3/2}),
	\quad 0<\|\nu\|_\infty\le M.
\end{equation}

For $z\in\mathbb T^N$, define
\[
\mathcal S P(z)=
\sum_{0<\|\nu\|_\infty\le M}
m(\xi_\nu)\widehat P(\nu)e^{2\pi i\nu\cdot z}.
\]
The function $\mathcal S P$ is real-valued since $m$ is real and even.
As $\widehat P(0)=1$, Parseval's identity together with
\eqref{eq:ce-discrete} and \eqref{eq:ce-symbol} gives
\[
\|\mathcal S P-2^{-j}C_DP-\gamma_j(P-1)\|_2
\lesssim B^{-3/2}\|P\|_2.
\]
Using $X_D=C_DF$, $\|C_D\|_{2\to2}\le1/2$ and \eqref{eq:ce-fejer},
we obtain
\[
\|\mathcal S P-2^{-j}X_D-\gamma_j(F-1)\|_2
\lesssim B^{-3/2}\|F\|_\infty+\|P-F\|_2=o(1).
\]
On the set in \eqref{eq:ce-zero}, $F=0$ and
$2^{-j}\tau X_D>2^{-j}\sqrt D/8=2^j/8$.
Since $|\gamma_j|\le1$, Chebyshev's inequality gives,
for all sufficiently large $j$,
\begin{equation}\label{eq:ce-poly}
	\left|\left\{z\in\mathbb T^N:
	\tau\mathcal S P(z)>2^j/16\right\}\right|
	\gtrsim1.
\end{equation}

\smallskip
\noindent\emph{Step 5. Passage to $\R^2$.}
Let $Q=[0,1]^2$ and choose $\chi\in C_c^\infty((-1,2)^2)$
such that $0\le\chi\le1$ and $\chi=1$ on $Q$.
For $\alpha\in\mathbb T^N$ and a positive integer $s$,
set $g_s(x)=\chi(x)P(\alpha+sAx)$.
Since $A^{\mathsf T}\nu\in\mathbb Z^2\setminus\{0\}$
for $0<\|\nu\|_\infty\le M$, we have
\[
\int_{k+Q}P(\alpha+sAx)\,\dd x
=\widehat P(0)=1,\quad k\in\mathbb Z^2.
\]
Thus $g_s\ge0$ and $1\le\|g_s\|_1\le9$.

For $\xi\ne0$, the homogeneity of $m$ gives
\[
\|T_\Omega(\chi e^{is\xi\cdot x})-m(\xi)\chi e^{is\xi\cdot x}\|_\infty
\lesssim\int_{\R^2}|m(\xi+\eta/s)-m(\xi)|\,|\widehat\chi(\eta)|\,\dd\eta
\longrightarrow0,
\]
since $m$ is bounded and continuous away from the origin.
For fixed $j$, applying this with $\xi=\xi_\nu$
for each $\nu\in\supp\widehat P\setminus\{0\}$
and using $\widehat P(0)=1$, we obtain
\[
T_\Omega g_s(x)
=T_\Omega\chi(x)+\chi(x)\mathcal S P(\alpha+sAx)+o(1)
\]
uniformly in $x$ and $\alpha$ as $s\to\infty$.
By translation invariance on $\mathbb T^N$ and
\eqref{eq:ce-poly},
\[
\int_{\mathbb T^N}
|\{x\in Q:\tau\mathcal S P(\alpha+sAx)>2^j/16\}|\,\dd\alpha
\gtrsim1.
\]
Since $\chi=1$ on $Q$ and
$\|T_\Omega\chi\|_\infty\lesssim\|\widehat\chi\|_1$,
taking $j$ sufficiently large and then $s$ sufficiently
large, we obtain, for some $\alpha\in\mathbb T^N$,
\[
|\{x\in Q:\tau T_\Omega g_s(x)>2^j/32\}|\gtrsim1.
\]
Taking $f=g_s/\|g_s\|_1$ gives \eqref{eq:ce-large}.
Thus $\|T_\Omega f\|_{\WL}\gtrsim2^j$, which proves
Theorem~\ref{thm:counterexample}.
\qed

\section*{Declaration of AI use}

During the preparation of this manuscript, the authors used
GPT-6 Astra to assist with mathematical computations, checking of parts of the proofs, and language
editing. The authors take full responsibility for the mathematical
arguments and the final content of the manuscript.

\section*{Acknowledgments}
J.~Chen, D.~Fan, and M.~Wang were partially supported by the National
Key R\&D Program of China under Grant No.~2022YFA1005703. Additional
support was provided by the National Natural Science Foundation of China
under Grant No.~12571109 (J.~Chen and D.~Fan), Grant No.~12371105
(D.~Fan), and Grant No.~12371100 (M.~Wang).


\begin{thebibliography}{99}
	
	\bibitem{Bhojak}
	A. Bhojak, \emph{On sharpness of \(L\log L\) criterion for weak type \((1,1)\) boundedness of rough operators}, C. R. Math. \textbf{362} (2024), 1205\textendash{}1213.
	\href{https://doi.org/10.5802/crmath.633}{DOI}.
	
	\bibitem{BhojakShrivastava}
	A. Bhojak and S. Shrivastava,
	\emph{Endpoint variation and jump inequalities for rough singular integrals},
	\href{https://arxiv.org/abs/2602.21888v4}{arXiv:2602.21888v4}, 2026.

	\bibitem{CZ}
	A. P. Calder\'on and A. Zygmund, \emph{On singular integrals}, Amer. J. Math. \textbf{78} (1956), 289\textendash{}309.
	
	\bibitem{CerdaCollMartin}
	J. Cerd\`a, H. Coll, and J. Mart\'in,
	\emph{Entropy function spaces and interpolation},
	J. Math. Anal. Appl. \textbf{304} (2005), 269\textendash{}295.
	\href{https://doi.org/10.1016/j.jmaa.2004.09.026}{DOI}.
	
	\bibitem{ChenZhu}
	J. Chen and X. Zhu, \emph{A note on weak type \(L^1\) boundedness of CZOs with rough kernels}, J. Math. Anal. Appl. \textbf{339} (2008), 438\textendash{}453.
	\href{https://doi.org/10.1016/j.jmaa.2007.06.066}{DOI}.
	
	\bibitem{ChenJiHC}
	Y. Chen and Z. Ji, \emph{Hausdorff--Choquet angular spaces and weak-type \((1,1)\) bounds for rough maximal operators},
	\href{https://arxiv.org/abs/2609.03785v2}{arXiv:2609.03785v2}, 2026.

	\bibitem{ChenJiOsc}
	Y. Chen and Z. Ji, \emph{Weak type \((1,1)\) bounds for rough oscillatory singular integrals},
	\href{https://arxiv.org/abs/2610.02789v3}{arXiv:2610.02789v3}, 2026.
	
	\bibitem{ChenJiWangWu}
	Y. Chen, Z. Ji, T. Wang, and H. Wu, \emph{On the relationship between block spaces and Orlicz spaces},
	\href{https://arxiv.org/abs/2606.16216}{arXiv:2606.16216}, 2026.
	
	\bibitem{ChenWangWu}
	Y. Chen, T. Wang, and H. Wu, \emph{Weak type \((1,1)\) bounds for singular integrals with rough kernels on block spaces},
	J. Math. Anal. Appl. \textbf{559} (2026), no.~1, Article 130447.
	\href{https://doi.org/10.1016/j.jmaa.2026.130447}{DOI}.
	
	\bibitem{ChristRubio}
	M. Christ and J. L. Rubio de Francia, \emph{Weak type $(1,1)$ bounds for rough operators, II},
	Invent. Math. \textbf{93} (1988), 225\textendash{}237.
	\href{https://doi.org/10.1007/BF01393693}{DOI}.
	
	\bibitem{CoifmanWeiss}
	R. R. Coifman and G. Weiss, \emph{Extensions of Hardy spaces and their use in analysis},
	Bull. Amer. Math. Soc. \textbf{83} (1977), no.~4, 569\textendash{}645.
	\href{https://doi.org/10.1090/S0002-9904-1977-14325-5}{DOI}.
	
	\bibitem{Connett}
	W. C. Connett, \emph{Singular integrals near \(L^1\)}, in
	\emph{Harmonic Analysis in Euclidean Spaces}, Proc. Sympos. Pure Math.
	\textbf{35}, Part~1, Amer. Math. Soc., Providence, RI, 1979,
	163\textendash{}165.
	
	\bibitem{DemeterQuas}
	C. Demeter and A. Quas, \emph{Weak-\(L^1\) estimates and ergodic theorems}, New York J. Math. \textbf{10} (2004), 169\textendash{}174.
	\href{https://nyjm.albany.edu/j/2004/10-10.pdf}{PDF}.
	
	\bibitem{FanPan}
	D. Fan and Y. Pan,
	\emph{Singular integral operators with rough kernels supported by subvarieties},
	Amer. J. Math. \textbf{119} (1997), no.~4, 799\textendash{}839.
	\href{https://doi.org/10.1353/ajm.1997.0024}{DOI}.
	
	\bibitem{FS}
	C. Fefferman and E. M. Stein, \emph{Some maximal inequalities}, Amer. J. Math. \textbf{93} (1971), 107\textendash{}115.
	
	\bibitem{GrafakosStefanovSurvey}
	L. Grafakos and A. Stefanov,
	\emph{Convolution Calder\'on\textendash{}Zygmund singular integral operators with rough kernels},
	in \emph{Analysis of Divergence} (Orono, ME, 1997), Appl. Numer. Harmon. Anal.,
	Birkh\"auser Boston, Boston, MA, 1999, 119\textendash{}143.
	\href{https://doi.org/10.1007/978-1-4612-2236-1_10}{DOI}.
	
	\bibitem{Lai}
	X. Lai, \emph{Weak $(1,1)$ estimate for maximal truncated rough singular integral operator},
	\href{https://arxiv.org/abs/2508.17737v3}{arXiv:2508.17737v3}, 2025.
	
	\bibitem{RicciWeiss}
	F. Ricci and G. Weiss, \emph{A characterization of \(H^1(\Sigma_{n-1})\)}, in
	\emph{Harmonic Analysis in Euclidean Spaces}, Proc. Sympos. Pure Math.
	\textbf{35}, Part~1, Amer. Math. Soc., Providence, RI, 1979,
	289\textendash{}294.
	
	\bibitem{Seeger}
	A. Seeger, \emph{Singular integral operators with rough convolution kernels},
	J. Amer. Math. Soc. \textbf{9} (1996), 95\textendash{}105.
	\href{https://doi.org/10.1090/S0894-0347-96-00185-3}{DOI}.
	
	\bibitem{Stefanov}
	A. Stefanov, \emph{Weak type estimates for certain Calder\'on\textendash{}Zygmund singular integral operators},
	Studia Math. \textbf{147} (2001), 1\textendash{}13.
	\href{https://doi.org/10.4064/sm147-1-1}{DOI}.
	
	\bibitem{HuangWang}
	Q. Huang and Z. Wang, \emph{Weak type \(L^1\) boundedness of CZOs with odd rough kernels},
	J. Math. Anal. Appl. \textbf{479} (2019), no.~1, 855\textendash{}871.
	\href{https://doi.org/10.1016/j.jmaa.2019.06.054}{DOI}.

\end{thebibliography}
\end{document}